\documentclass{article}

\usepackage{bbm}
\usepackage{amsfonts}
\usepackage{}
\usepackage{amsmath}
\allowdisplaybreaks
\usepackage{amssymb}
\usepackage{fancyhdr}
\usepackage{latexsym}
\usepackage{mathrsfs}
\usepackage{amsthm}
\usepackage{cite}
\usepackage{enumerate}
\usepackage{indentfirst}
\usepackage[T1]{fontenc}
\usepackage{xcolor}

\newtheorem{theorem}{Theorem}[section]

\newtheorem{lemma}[theorem]{Lemma}

\newtheorem{remark}[theorem]{Remark}

\newtheorem{corollary}[theorem]{Corollary}

\newcommand{\dd}{\,\mathrm d}

\makeatletter 
\renewcommand\theequation{\thesection.\arabic{equation}}
\@addtoreset{equation}{section}
\makeatother

\numberwithin{equation}{section}

\begin{document}
\begin{center}
\textbf{Stability of invariant measures for the stochastic Navier--Stokes equations in unbounded domains
}\\
\end{center}
\begin{center}
{\sc Junyan Tan$^{1}$ Daiwen Huang$^1$ Lan Wen$^1$ and  Zhaoyang Qiu$^{2,*}$}\\
{\small $^1$ Institute of Applied Physics and Computational Mathematics, Beijing 100088, China\\
$^2$  College of Meteorology and Oceanography, National University of Defense Technology, Changsha 410073, China}
\end{center}
\vspace{-0.5cm}

\renewcommand{\theequation}{\arabic{section}.\arabic{equation}}
\numberwithin{equation}{section}
\footnote[0]{\hspace*{-7.4mm}
$^*$Corresponding author 
\\{E-mail addresses: tanjunyan25@gscaep.ac.cn (J. Tan),
zhqmath@163.com (Z. Qiu),
lanwen202607@163.com (L. Wen)},
huangdaiwenHDW@163.com (D. Huang).
}
\begin{abstract}
In this paper, we investigate the stability of invariant measures  for the two-dimensional stochastic Navier–Stokes equations driven by additive or multiplicative noise in an unbounded channel. The main difficulty arises from the non-compactness of Sobolev embeddings in unbounded domains and the limited availability of uniform higher-order moment estimates for solutions driven by multiplicative noise. To overcome these difficulties, we establish uniform tail-ends estimates by combining a stream function approach with logarithmic energy estimates and a stopping time argument. In particular, our method avoids the need for uniform higher-order moment estimates and extends the deterministic result of Wang~\cite{Wang2023} to the stochastic setting. For additive noise, an approximation argument allows us to treat general Hilbert–Schmidt noise coefficients taking values in the energy space $H$. As an application, we prove the tightness of the family of invariant measures uniformly with respect to the noise intensity and show that every weak limit of invariant measures is an invariant measure of the limiting system. Furthermore, we establish the upper semicontinuity of the sets of invariant measures with respect to the noise intensity in the Wasserstein space $\mathcal P_2(H)$.
\end{abstract}

\section{Introduction}\label{introduction}
\noindent\textbf{1.1. Physical Background and Research Progress.}
The Navier--Stokes equations are fundamental equations in fluid mechanics describing the motion of viscous incompressible fluids~\cite{Ladyzhenskaya1958,Temam1977} and have widespread applications in physics, engineering and geophysical fluid dynamics. In many physical situations, fluid flows are subject to random fluctuations arising from environmental uncertainties, external perturbations and unresolved small-scale processes. The stochastic Navier--Stokes equations provide a natural mathematical framework for modeling such phenomena and understanding the influence of random perturbations on fluid motion. In particular, the study of the long-term dynamics and statistical properties of the stochastic Navier--Stokes equations has attracted considerable attention over the past few decades. In this paper, we consider the following stochastic Navier--Stokes equations in an unbounded channel $\mathcal{O}=\mathbb{R}\times(0,d)$ with $d>0$
\begin{equation}\label{equation of stochastic NS}
\left\{
\begin{aligned}
&\dd u+\bigl(-\nu\Delta u+(u\cdot\nabla)u+\nabla p\bigr)\dd t=f\dd t+G(u)\dd W_t,\quad &&x\in\mathcal O,\ t>0,\\
&\nabla\cdot u=0,\quad &&x\in\mathcal O,\ t>0,\\
&u(t,x)=0,\quad &&x\in\partial\mathcal O,\ t>0,\\
&u(0,x)=u_0(x),\quad &&x\in\mathcal O,
\end{aligned}
\right.
\end{equation}
where $u=(u_1,u_2)$ and $p$ are the velocity and the pressure of the fluid, respectively. Here $\nu>0$ is the kinematic viscosity, $f\in L^2(\mathcal O;\mathbb R^2)$ is a time-independent deterministic force, $u_0$ is the initial velocity and $G$ is the noise coefficient. Let $U$ be a separable Hilbert space equipped with inner product $(\cdot,\cdot)_U$ and let $W$ be an $\{\mathcal F_t\}_{t\geq0}$-adapted cylindrical Wiener process on $U$ defined on a stochastic basis $(\Omega,\mathcal F,\{\mathcal F_t\}_{t\geq0},\mathbb P)$.

Over the past few decades, considerable attention has been devoted to the mathematical analysis of the stochastic Navier–Stokes equations, covering a wide range of topics, including the well-posedness and regularity of solutions~\cite{AgrestiVeraar2025}, large deviations~\cite{ChueshovMillet2010,HeShuWenWu2026}, long-term dynamics~\cite{ZhangCaraballoYang2025}, and statistical properties. Among these topics, the investigation of the long-term behavior of solutions, particularly the existence and stability of random attractors, invariant measures, ergodicity and mixing properties, has attracted increasing interest. These problems are of fundamental importance for understanding the influence of random perturbations on the asymptotic behavior of fluid flows and the statistical mechanisms underlying turbulence.

From a physical point of view, invariant measures characterize the statistically stationary states of randomly forced fluid flows and provide a mathematical framework for describing the long-term statistical properties of physical observables, such as kinetic energy and enstrophy.  The stability of invariant measures with respect to the noise intensity provides insight into the robustness of the statistical equilibria of fluid flows under variations in the strength of random perturbations.  

Significant progress has been made in understanding the long-term dynamics and statistical properties of the stochastic Navier--Stokes equations. In particular, the existence of stationary solutions and invariant measures was investigated in~\cite{FlandoliGatarek1995,Flandoli1994}. In the case of unbounded domains, Brze\'zniak and Li~\cite{BrzezniakLi2006} investigated the asymptotic compactness and the existence of absorbing sets, while Wang~\cite{Wang2012} proved the existence of periodic random attractors. Later, by using the sequentially weak Feller property~\cite{MaslowskiSeidler1999}, Brze\'zniak, Motyl and Ondrej\'at~\cite{BrzezniakMotylOndrejat2017} proved the existence of invariant measures for the stochastic Navier--Stokes equations in two-dimensional unbounded domains. More recently, Wang, Kinra and Mohan~\cite{WangKinraMohan2023} studied the asymptotically autonomous robustness in probability of random attractors for the stochastic Navier--Stokes equations on unbounded Poincar\'e domains.

However, much less is known about the stability of invariant measures of stochastic fluid dynamical models with respect to the noise intensity in unbounded domains. One of the main difficulties in studying this problem is to establish the tightness of the family of invariant measures. In bounded domains, this can usually be achieved by combining suitable a priori estimates with the compactness of Sobolev embeddings. Unfortunately, this approach does not work directly in unbounded domains since the Sobolev embedding is no longer compact.

In this paper, we are concerned with the method of uniform tail-ends estimates, which was first introduced by Wang~\cite{Wang1999} to establish the existence of attractors of the reaction--diffusion equations on $\mathbb{R}^n$, and the stability of invariant measures for the two-dimensional stochastic Navier--Stokes equations driven by additive or multiplicative noise in an unbounded channel. For related studies, see, for instance,~\cite{LiWangWang2022,ChenDongJiangZhai2020,QiuHuangWang2026S,LiuLiZeng2026,LiWang2026InfiniteDelay,XiaoShen2026}. We now present the main results of this paper.

\noindent\textbf{1.2. Our results.} We first introduce the relevant functional spaces, operators and state our assumptions on the noise coefficient. We denote by $H$ the closure of $\{\varphi\in C_c^\infty(\mathcal O;\mathbb R^2): \nabla\cdot\varphi=0\}$ in $L^2(\mathcal O;\mathbb R^2)$, and let $V:=H_0^1(\mathcal O;\mathbb R^2)\cap H$. We equip $H$ with the $L^2(\mathcal O)$ inner product $(\cdot,\cdot)_H$ and the norm $\|\cdot\|_H$, and $V$ with the norm $\|v\|_V:=\|\nabla v\|_{L^2(\mathcal O)}$. Then the Poincar\'e inequality gives  $\|v\|_H^2\le\lambda^{-1}\| v\|_V^2$ for every $v\in V$. Let $\{e_j\}_{j\geq 1}$ be an orthonormal basis of $U$. We denote by $\mathcal L_2(U,H)$ and $\mathcal L_2(U,V)$ the spaces of Hilbert--Schmidt operators from $U$ into $H$ and $V$, respectively. From now on, we denote $L^2(\mathcal O;\mathbb R^2)$ by $L^2(\mathcal O)$, $H_0^1(\mathcal O;\mathbb R^2)$ by $H^1_0(\mathcal O)$, and use the similar notations for other spaces.
Let $P:L^2(\mathcal O)\rightarrow H$ be the Leray projection, $A:=-P\Delta$, $B(u,v):=P((u\cdot\nabla)v)$, and $b(u,v,w):=\int_{\mathcal O}((u\cdot\nabla)v)\cdot w\dd x$. Denote by the domain $D(A)=H^2(\mathcal O)\cap V$, then $D(A^\frac{1}{2})=V$. Using these notations, we can write \eqref{equation of stochastic NS} in the abstract form
\begin{equation}\label{euqation of SNS}
\dd u+\big(\nu Au+B(u,u)\big)\dd t=Pf\dd t+G(u)\dd W_t.
\end{equation}

In this paper, we consider both additive noise and multiplicative noise and impose the following conditions. 

(H.1) Assume that $G(v)\equiv Q$ for every $v\in H$, where $Q\in\mathcal L_2(U;H)$ is a fixed operator.

(H.2) Assume that $G:H\to\mathcal L_2(U;H)$, and there exists a constant $L_G\geq 0$ such that for every $u,v\in H$
\begin{equation*}
\sum_{j=1}^{\infty}\bigl|(G(u)e_j)(x)-(G(v)e_j)(x)\bigr|^2
\leq L_G^2|u(x)-v(x)|^2,\quad \text{a.e. }x\in\mathcal O.
\end{equation*}

(H.3) Assume that $G:V\to\mathcal L_2(U;V)$, and there exist a nonnegative function $h\in L^2(\mathcal O)$ and a constant $\ell\geq 0$ with $\ell^2<2\nu\lambda$ such that for every $u\in V$
\begin{equation*}
\left(\sum_{j=1}^{\infty}|(G(u)e_j)(x)|^2\right)^{1/2}\leq h(x)+\ell|u(x)|,\quad \text{a.e. }x\in\mathcal O,
\end{equation*}
and
\begin{equation*}
\left(\sum_{j=1}^{\infty}|\nabla(G(u)e_j)(x)|^2\right)^{1/2}\leq h(x)+\ell|\nabla u(x)|,\quad \text{a.e. }x\in\mathcal O.
\end{equation*}

\begin{remark}\label{remark of H1 and H2}
\textup{(i)} Condition \textup{(H.2)} implies that $G:H\to\mathcal L_2(U;H)$ is globally Lipschitz. Indeed, for every $u,v\in H$, we have
\begin{equation}\label{Lips of G from H to L2UH}
\begin{aligned}
\|G(u)-G(v)\|_{\mathcal L_2(U;H)}^2
&=\int_{\mathcal O}\sum_{j=1}^{\infty}\bigl|(G(u)e_j)(x)-(G(v)e_j)(x)\bigr|^2\dd x\\
&\leq L_G^2\int_{\mathcal O}|u(x)-v(x)|^2\dd x
=L_G^2\|u-v\|_H^2.
\end{aligned}
\end{equation}

\textup{(ii)} Moreover, condition \textup{(H.3)} implies the linear growth condition on $G$. Indeed, for each $u\in H$ and $\delta>0$, we have
\begin{align*}
\|G(u)\|_{\mathcal L_2(U;H)}^2
&=\int_{\mathcal O}\sum_{j=1}^{\infty}|(G(u)e_j)(x)|^2\dd x\\
&\leq\int_{\mathcal O}\bigl(h(x)+\ell|u(x)|\bigr)^2\dd x\\
&\leq (1+C_\delta)\|h\|_{L^2(\mathcal O)}^2+(1+\delta)\ell^2\|u\|_H^2.
\end{align*}
Since $\ell^2<2\nu\lambda$, we may choose $\delta>0$ sufficiently small such that $(1+\delta)\ell^2<2\nu\lambda$. Setting $a=(1+C_\delta)\|h\|_{L^2(\mathcal O)}^2$ and $b=(1+\delta)\ell^2$ we obtain
\begin{equation}\label{linear growth of G in H}
\|G(u)\|_{\mathcal L_2(U;H)}^2\leq a+b\|u\|_H^2,\qquad u\in H,
\end{equation}
where $a\geq 0$ and $0\leq b<2\nu\lambda$.

\textup{(iii)} Condition \textup{(H.3)} also implies that $G:V\to\mathcal L_2(U;V)$ satisfies the linear growth condition. Indeed, for every $u\in V$, we have
\begin{equation}\label{linear growth of G in V}
\begin{aligned}
\|G(u)\|_{\mathcal L_2(U;V)}^2
&=\sum_{j=1}^{\infty}\|G(u)e_j\|_V^2=\int_{\mathcal O}\sum_{j=1}^{\infty}|\nabla(G(u)e_j)(x)|^2\dd x\\
&\leq\int_{\mathcal O}\bigl(h(x)+\ell|\nabla u(x)|\bigr)^2\dd x\leq2\|h\|_{L^2(\mathcal O)}^2+2\ell^2\|u\|_V^2\leq C(1+\|u\|_V^2).
\end{aligned}
\end{equation}
\end{remark}

For $k>0$, let $\mathcal O_k=(-k,k)\times(0,d)$. Our first result is the uniform tail-ends estimates for solutions of \eqref{euqation of SNS}.
\begin{theorem}\label{theorem of tail-estimate}
For each $u_0\in H$, let $u(t;u_0)$ denote the unique solution of \eqref{euqation of SNS} with $u(0;u_0)=u_0$.

\noindent\textup{(i)} For the additive noise case, assume that \textup{(H.1)} holds. Then, for every $\varepsilon>0$ and  $R>0$, there exist $K=K(\varepsilon)\geq 1$ and $T=T(R,\varepsilon)>0$ such that for each $k\geq K$
\begin{equation}\label{ineq of end-tail estimate}
\sup_{\substack{u_0\in H\\ \|u_0\|_H\leq R}} \sup_{t\geq T}\mathbb E\left[\int_{\mathcal O\setminus \mathcal O_k}|u(t,x;u_0)|^2\dd x\right]<\varepsilon.
\end{equation}
\noindent\textup{(ii)} For the multiplicative noise case, assume that both \textup{(H.2)} and \textup{(H.3)} hold. Then \eqref{ineq of end-tail estimate} also holds.
\end{theorem}

Recently, by employing the scalar stream function to overcome the difficulty arising from the divergence-free constraint, Wang~\cite{Wang2023} established uniform tail-ends estimates for the deterministic two-dimensional Navier--Stokes equations in an unbounded channel-like domain. In the present paper, Theorem~\ref{theorem of tail-estimate} extends the result of~\cite{Wang2023} to the stochastic setting. This extension presents several substantial difficulties. In deriving the uniform tail-ends estimates, Wang~\cite{Wang2023} established the following crucial energy inequality (see (3.14) in~\cite{Wang2023}):
\begin{equation}\label{1.7}
\begin{aligned}
&\mathrm d\|\psi_k u(t)\|_{L^2(\mathcal O)}^2+\alpha\|\psi_k u(t)\|_{L^2(\mathcal O)}^2\mathrm dt
\\
&\quad\leq \frac{C}{k}\bigl(\|u_t(t)\|_H^2+\|u(t)\|_H^6+2\|u(t)\|_V^2+\|f\|_{L^2(\mathcal O)}^2\bigr)\mathrm dt
+C\|\psi_k f\|_{L^2(\mathcal O)}^2\mathrm dt,
\end{aligned}
\end{equation}
where $\psi_k$ is the cut-off function introduced in Section~2.2. We see that controlling the terms on the right-hand side of \eqref{1.7} relies essentially on uniform estimates of the time derivative of the velocity field in $L^2(t,t+1;H)$. Unfortunately, due to the temporal irregularity of the Wiener process, such estimates are generally unavailable in the stochastic setting. Even on time intervals $[s,t]$ where the drift belongs to $L^2(s,t;H)$, the solutions are in general only $\alpha$-H\"older continuous in time with values in $H$ for every $\alpha\in(0,1/2)$.

To overcome this difficulty, we  derive the following energy inequality for every $0<\delta<2\nu\lambda$ and $k\geq1$
\begin{equation*}
\begin{aligned}
&\dd\|\psi_k u(t)\|_{L^2(\mathcal O)}^2+(2\nu\lambda-\delta)\|\psi_k u(t)\|_{L^2(\mathcal O)}^2\dd t\leq\biggl[\|\psi_k G(u(t))\|_{\mathcal L_2(U;L^2(\mathcal O))}^2+C_\delta\|\psi_k f\|_{L^2(\mathcal O)}^2\\
&\qquad+\frac{C}{k}\bigl(1+\|u(t)\|_H^4+\|u(t)\|_V^2+\|u(t)\|_H\|D(u(t))\|_H+\|f\|_{L^2(\mathcal O)}^2\bigr)\biggr]\dd t+\dd M_k(t),
\end{aligned}
\end{equation*}
where $D(u)$ and $M_k$ are defined in Section~2.3. Comparing the above energy inequality with that established by Wang~\cite{Wang2023}, we see that our energy inequality no longer requires uniform estimates of the time derivative of the velocity field.

Although we no longer need uniform estimates of the time derivative of the velocity field, another major difficulty is to control the higher-order terms on the right-hand side of the above energy inequality. In the deterministic case, these terms can be controlled by uniform regularity estimates for the solutions and the uniform Gronwall lemma. However, in the case of multiplicative noise, the available uniform moment estimates under our assumptions may hold only up to some order $p>2$, which may be insufficient to directly control the higher-order nonlinear terms in the localized energy inequality. To circumvent this difficulty, we apply the It\^o formula to the \emph{log}-type functional and then establish uniform estimates in probability for the higher-order norms of the solutions. By combining these estimates with a stopping time argument, we are able to control the higher-order nonlinear terms on the right-hand side of the above energy inequality, thereby avoiding the need for uniform higher-order moment estimates.

Furthermore, we have additional difficulty arising from the It\^o correction term associated with the multiplicative noise, which cannot be controlled by the usual global Lipschitz and linear growth conditions. To address this issue, we impose a spatially localized growth condition on the noise coefficient, under which the It\^o correction term can be absorbed into the localized viscous dissipation and a remainder that vanishes as the cut-off radius tends to infinity. Moreover, in the case of additive noise, we employ an approximation technique together with uniform continuous dependence estimates to establish the uniform tail-ends estimates for the general Hilbert--Schmidt noise coefficient $Q\in\mathcal L_2(U,H)$, without imposing additional $V$-spatial regularity assumption $Q\in\mathcal L_2(U,V)$.

We believe that the approach developed in this paper is of independent interest and can be adapted to establish uniform tail-ends estimates for other stochastic fluid dynamical systems in unbounded domains, including the stochastic Boussinesq equations and the stochastic magnetohydrodynamic (MHD) equations. Such estimates may provide a useful tool for investigating the long-term dynamics of these stochastic systems.

As an application of the uniform tail-ends estimates, we next establish the stability of invariant measures with respect to the noise intensity for the two-dimensional stochastic Navier--Stokes equations in an unbounded channel. To the best of our knowledge, this is the first result on the stability of invariant measures with respect to the noise intensity for stochastic fluid dynamical equations in unbounded domains.

For $\eta\in[0,1]$, we consider \eqref{euqation of SNS} with noise intensity $\eta$ and denote the unique solution by $u^\eta$. Then $u^\eta$ satisfies
\begin{equation}\label{SNS with noise intensity}
\begin{cases}
\dd u^\eta+\bigl(\nu Au^\eta+B(u^\eta,u^\eta)\bigr)\dd t
    =Pf\dd t+\eta G(u^\eta)\dd W_t,\\
u^\eta(0)=u_0\in H.
\end{cases}
\end{equation}
The existence of solutions and invariant measures for the two-dimensional stochastic Navier--Stokes equations driven by multiplicative noise in unbounded Poincar\'e domains was established by Brze\'zniak, Motyl~\cite{BrzezniakMotyl2013} and Brze\'zniak, Motyl, Ondrej\'at~\cite{BrzezniakMotylOndrejat2017}, respectively. In the present paper, for every $\eta\in[0,1]$, $p\geq 2$, system \eqref{SNS with noise intensity} has a unique solution $u^\eta\in L^p(\Omega; C([0,T];H)\cap L^2(0,T;V))$ and at least one invariant measure on $H$. We denote by $\mathcal I^\eta$ the set of invariant measures of \eqref{SNS with noise intensity} on $H$. Then we have the following:

\begin{theorem}\label{theorem of stability of invariant measures}
Assume that either \textup{(H.1)} holds or both \textup{(H.2)} and
\textup{(H.3)} hold.
Let $\{\eta_n\}_{n\geq 1}\subset[0,1]$ satisfy $\eta_n\to\eta_0\in[0,1]$. Then for each $n\geq1$ and $\mu^{\eta_n}\in\mathcal I^{\eta_n}$, there exist a subsequence $\{\mu^{\eta_{n_k}}\}_{k\geq1}$ of $\{\mu^{\eta_n}\}_{n\geq 1}$
and $\mu^{\eta_0}\in\mathcal I^{\eta_0}$ such that $\mu^{\eta_{n_k}}\rightarrow \mu^{\eta_0}$ weakly.
\end{theorem}
Theorem~\ref{theorem of stability of invariant measures} implies that any limit of a sequence of invariant measures of \eqref{SNS with noise intensity} must be an invariant measure of the limiting equation.

The main difficulty in establishing Theorem~\ref{theorem of stability of invariant measures} is to prove the tightness of the family of invariant measures in the phase space $H$. In bounded domains, such tightness can often be established by means of suitable uniform estimates and the compactness of Sobolev embeddings. However, this approach breaks down in unbounded domains since the embedding $V\hookrightarrow H$ is non-compact. To overcome this difficulty, we apply the uniform tail-ends estimates and the local compactness of Sobolev embeddings to construct a compact subset of $H$, and then establish the tightness of the entire family of invariant measures in $H$. The stability of invariant measures then follows from the continuous dependence in probability of solutions on the noise intensity, uniformly with respect to initial data in bounded subsets of $H$.

\begingroup

We next show that the convergence in Theorem~\ref{theorem of stability of invariant measures} also holds in the quadratic Wasserstein distance. The space $\mathcal P(H)$ of Borel probability measures on $H$ is endowed with the topology of weak convergence. Let $C_b(H)$ be the space of bounded continuous real-valued functions on $H$. For $\mu\in\mathcal P(H)$, let
\begin{align*}
m_2(\mu)=\int_H\|u_0\|_H^2\mu(\dd u_0),\qquad
\mathcal P_2(H)=\{\mu\in\mathcal P(H):m_2(\mu)<\infty\}.
\end{align*}
For $\mu_1,\mu_2\in\mathcal P_2(H)$, let $\mathcal C(\mu_1,\mu_2)$ denote the set of all couplings of $\mu_1$ and $\mu_2$. The quadratic Wasserstein distance between $\mu_1$ and $\mu_2$ is defined by
\begin{align*}
W_2(\mu_1,\mu_2)=\left(\inf_{\pi\in\mathcal C(\mu_1,\mu_2)}
\int_{H\times H}\|x-y\|_H^2\pi(\dd x,\dd y)\right)^{1/2}.
\end{align*}

For $\eta\in[0,1]$, let $\{P_t^\eta\}_{t\geq0}$ be the transition semigroup associated with \eqref{SNS with noise intensity} defined by
\begin{align*}
P_t^\eta\varphi(u_0)=\mathbb E\left[\varphi(u^\eta(t;u_0))\right],\qquad
\varphi\in C_b(H),\quad u_0\in H,\quad t\geq0.
\end{align*}

\begin{theorem}\label{theorem of Wasserstein convergence of invariant measures}
Assume that either \textup{(H.1)} holds or both \textup{(H.2)} and \textup{(H.3)} hold.

\noindent\textup{(i)} There exists $p>2$ such that
\begin{align}\label{uniform pth moment bound for invariant measures}
\sup_{\eta\in[0,1]}\sup_{\mu^\eta\in\mathcal I^\eta}
\int_H\|u_0\|_H^p\mu^\eta(\dd u_0)<\infty.
\end{align}

\noindent\textup{(ii)} Let $\eta_n\to\eta_0$ in $[0,1]$ and let $\mu^{\eta_n}\in\mathcal I^{\eta_n}$ for every $n\geq1$. Then there exist a subsequence $\{\mu^{\eta_{n_k}}\}_{k\geq1}$ and $\mu^{\eta_0}\in\mathcal I^{\eta_0}$ such that
\begin{align}\label{convergence of invariant measures in the quadratic Wasserstein distance}
\lim_{k\to\infty}W_2(\mu^{\eta_{n_k}},\mu^{\eta_0})=0.
\end{align}
Moreover, \eqref{convergence of invariant measures in the quadratic Wasserstein distance} holds for every subsequence converging weakly on $H$ to $\mu^{\eta_0}$.
\end{theorem}
\endgroup

Finally, we remark that the uniform tail-ends estimates established in this paper can also be used to investigate other aspects of the long-term dynamics of stochastic Navier--Stokes equations in unbounded domains, such as the existence and asymptotic properties of random attractors and measure attractors. We will present the corresponding results in our forthcoming work.

The remainder of this paper is organized as follows. In Section~2, we derive the uniform tail-ends estimates. In Section~3, we establish the tightness of the family of invariant measures and prove their stability with respect to the noise intensity. We then prove the convergence of invariant measures in the Wasserstein distance. The Appendix is devoted to the well-posedness and regularity of solutions.

\section{Uniform Tail-ends Estimates}\label{section of end-tail estimates}

In this section, we prove Theorem~\ref{theorem of tail-estimate}. We first derive uniform a priori estimates for solutions of \eqref{euqation of SNS}. We then use the scalar stream function as well as  a stopping time argument to establish the uniform tail-ends estimates for both additive and multiplicative noises.

\noindent\textbf{2.1. A Priori Estimates.} In this part, we derive some a priori estimates that will be used later.

\begin{lemma}\label{lemma of pth moment estimates}
Assume that either \textup{(H.1)} holds or both \textup{(H.2)} and \textup{(H.3)} hold. Then there exist $p\in (2, \frac{2\nu \lambda}{b}+1)$ and $c_1,c_2>0$ such that, for every $s\geq0$ and every $\mathcal F_s$-measurable $u(s)$ satisfying $\mathbb E\left[\|u(s)\|_H^p\right]<\infty$, the solution of \eqref{euqation of SNS} satisfies
\begin{equation}\label{ineq of pth moment}
\mathbb E \left[\|u(t)\|_H^p\right] \leq e^{-c_1(t-s)} \mathbb E\left[\|u(s)\|_H^p\right]+ c_2, \qquad t\geq s,
\end{equation}
where $c_1$ and $c_2$ are independent of $s$, $t$ and $u(s)$.
\end{lemma}
\begin{proof}
Using the It\^o formula for $\|u(r)\|_H^2$ we have
\begin{equation}\label{id of ito of H-energy}
\begin{aligned}
\dd\|u(r)\|_H^2
&= \Bigl(-2\nu\|u(r)\|_V^2+ 2(f,u(r))_{L^2(\mathcal O)}
+\|G(u(r))\|_{\mathcal L_2(U;H)}^2\Bigr) \dd r\\
&\quad+2\bigl(G(u(r)) \dd W_r, u(r)\bigr)_H.
\end{aligned}
\end{equation}
Let $p>2$. Applying the It\^o formula to $\|u(r)\|_H^p$ we obtain
\begin{align*}
\dd\|u(r)\|_H^p
&=-p\nu\|u(r)\|_H^{p-2}\|u(r)\|_V^2\dd r
+p\|u(r)\|_H^{p-2}(f,u(r))_{L^2(\mathcal O)}\dd r+\frac p2\|u(r)\|_H^{p-2}\|G(u(r))\|_{\mathcal L_2(U;H)}^2\dd r\\
&\quad+\frac{p(p-2)}2\|u(r)\|_H^{p-4}\|G(u(r))^*u(r)\|_U^2\dd r+p\|u(r)\|_H^{p-2}\bigl(G(u(r))\dd W_r,u(r)\bigr)_H.
\end{align*}
By the Poincar\'e inequality we have
\[
-p\nu\|u(r)\|_H^{p-2}\|u(r)\|_V^2
\leq-p\nu\lambda\|u(r)\|_H^p.
\]
By the Cauchy--Schwarz inequality we obtain
\[
p\|u(r)\|_H^{p-2}(f,u(r))_{L^2(\mathcal O)}
\leq p\|f\|_{L^2(\mathcal O)}\|u(r)\|_H^{p-1}.
\]
Since
\[
\|G(u(r))^*u(r)\|_U^2
\leq\|G(u(r))\|_{\mathcal L_2(U;H)}^2\|u(r)\|_H^2,
\]
by \eqref{linear growth of G in H} we obtain
\begin{align*}
&\frac p2\|u(r)\|_H^{p-2}\|G(u(r))\|_{\mathcal L_2(U;H)}^2
+\frac{p(p-2)}2\|u(r)\|_H^{p-4}\|G(u(r))^*u(r)\|_U^2\\
&\quad\leq\frac{p(p-1)}2\|u(r)\|_H^{p-2}
\|G(u(r))\|_{\mathcal L_2(U;H)}^2\\
&\quad\leq\frac{p(p-1)}2a\|u(r)\|_H^{p-2}
+\frac{p(p-1)}2b\|u(r)\|_H^p,
\end{align*}
where $a\geq0$ and $0\leq b<2\nu\lambda$ are independent of $s$, $t$ and $u(s)$.
Since $b<2\nu\lambda$, we may choose $p>2$ such that $(p-1)b<2\nu\lambda$.
By the Young inequality we obtain
\[
p\|f\|_{L^2(\mathcal O)}\|u(r)\|_H^{p-1} +\frac{p(p-1)}2 a\|u(r)\|_H^{p-2}
\leq \frac p4\bigl(2\nu\lambda- (p-1)b\bigr) \|u(r)\|_H^p+ c_3,
\]
where $c_3>0$ depends only on $p$, $\nu$, $\lambda$, $a$, $b$ and $f$ but not on $s$, $t$ or $u(s)$.
Combining the above estimates we obtain
\begin{equation}\label{diff pth-moment ineq of H-energy of u}
\begin{aligned}
\dd\|u(r)\|_H^p
\leq \Bigl(-\frac p4\bigl(2\nu\lambda-(p-1)b\bigr)\|u(r)\|_H^p+c_3\Bigr) \dd r+p\|u(r)\|_H^{p-2}\bigl(G(u(r))\dd W_r,u(r)\bigr)_H.
\end{aligned}
\end{equation}
We set $c_1=\frac p4\bigl(2\nu\lambda-(p-1)b\bigr)>0,$
where $c_1$ depends only on $p$, $\nu$, $\lambda$ and $b$ but not on $s$, $t$ or $u(s)$.

For every $t\geq s$, we multiply \eqref{diff pth-moment ineq of H-energy of u} by $e^{c_1(r-s)}$ and integrate from $s$ to $t$, then take expectations to obtain
\[
\mathbb E\bigl[\|u(t)\|_H^p\bigr]
\leq e^{-c_1(t-s)}\mathbb E\bigl[\|u(s)\|_H^p\bigr]
+\frac{c_3}{c_1}\bigl(1-e^{-c_1(t-s)}\bigr).
\]
Taking $c_2=c_3/c_1$ we obtain \eqref{ineq of pth moment}, where $c_2$ depends only on $p$, $\nu$, $\lambda$, $a$, $b$ and $f$ but not on $s$, $t$ or $u(s)$. This completes the proof.
\end{proof}

As an immediate consequence of Lemma \ref{lemma of pth moment estimates}, we have the following result.
\begin{corollary}\label{corollary of pth moment estimates}
Assume that either \textup{(H.1)} holds or both \textup{(H.2)} and \textup{(H.3)} hold. Let $p\in (2, \frac{2\nu \lambda}{b}+1)$ be the number as in Lemma~\ref{lemma of pth moment estimates}. Then  for every $R>0$, there exists $T_0=T_0(R)>0$ such that for every $u_0\in H$ with $\|u_0\|_H\leq R$ and $t\geq T_0(R)$, the solution of \eqref{euqation of SNS} with initial value $u_0$ satisfies
\begin{equation}\label{ineq of uniform moment estimates}
\mathbb E\left[\|u(t)\|_H^p\right]\leq c_4,
\end{equation}
where the constant $c_4\geq 1$ is independent of $R$, $u_0$ and $t$.
\end{corollary}

We next establish the following regularity estimates of solutions.
\begin{lemma}\label{lemma of uniform estimates in probability}
Assume that either \textup{(H.1)} holds with $Q\in\mathcal L_2(U;V)$ or both \textup{(H.2)} and \textup{(H.3)} hold. Then for every $R>0$, $L\geq 1$, $u_0\in H$ with $\|u_0\|_H\leq R$ and $t\geq T_0(R)+L+1$, there exists $s\in[t-L-1,t-L]$, independent of $\omega\in\Omega$, such that the solution $u$ of \eqref{euqation of SNS} with initial value $u_0$ satisfies
\begin{equation}\label{ineq of uniform V norm at s}
\mathbb E\left[\|u(s)\|_V^2\right]\leq c_5,
\end{equation}
where the constant $c_5$ depends only on $p$, $\nu$, $\lambda$, $a$, $b$ and $f$ but not on $R$, $L$, $u_0$ or $t$. Moreover, for every $L\geq 1$ and $\gamma\in(0,1)$, there exists a constant $J=J(L,\gamma)>0$, independent of $R$, $u_0$ and $t$, such that for the same $s$ we have
\begin{equation}\label{ineq of uniform estimates in probability}
\mathbb P\left(\sup_{s\leq r\leq t}\left(\|u(r)\|_H^2+\|u(r)\|_V^2\right)+\int_s^t\|Au(r)\|_H^2\dd r\geq J\right)\leq\gamma.
\end{equation}
\end{lemma}
\begin{proof}
We set $t_0=t-L-1$, and then $t_0\geq T_0(R)$. Integrating \eqref{id of ito of H-energy} from $t_0$ to $\rho$ and then take supremum of $\rho$ over $[t_0, r]$ with $r\in I=[t_0+1,t]$ we obtain
\begin{align}\label{int of identity of H-energy}
\sup_{\rho\in [t_0, r]}\|u(\rho)\|_H^2+2\nu\int_{t_0}^r\|u(\xi)\|_V^2\dd\xi
&\leq 2\|u(t_0)\|_H^2+4\int_{t_0}^r\left|(f,u(\xi))_{L^2(\mathcal O)}\right|\dd\xi+2\int_{t_0}^r\|G(u(\xi))\|_{\mathcal L_2(U;H)}^2\dd\xi\nonumber\\
&\quad+4\sup_{\rho\in [t_0, r]}\left|\int_{t_0}^\rho(G(u(\xi))\dd W_\xi,u(\xi))_H\right|.
\end{align}
By the BDG inequality and the Young inequality we obtain
\begin{align*}
&\mathbb E\left[\sup_{\rho\in [t_0, r]}\left|4\int_{t_0}^\rho(G(u(\xi))\dd W_\xi,u(\xi))_H\right|\right]\\
&\leq c_6\mathbb E\left[\sup_{\rho\in [t_0, r]}\|u(\rho)\|_H
\left(\int_{t_0}^r\|G(u(\xi))\|_{\mathcal L_2(U;H)}^2\dd\xi\right)^{1/2}\right]\\
&\leq\frac12\mathbb E\left[\sup_{\rho\in [t_0, r]}\|u(\rho)\|_H^2\right]
+c_7\mathbb E\left[\int_{t_0}^r\|G(u(\xi))\|_{\mathcal L_2(U;H)}^2\dd\xi\right],
\end{align*}
where $c_6,c_7>0$ are independent of $R$, $L$, $u_0$ and $t$. By \eqref{linear growth of G in H} and \eqref{ineq of uniform moment estimates} we have
\begin{align*}
2\mathbb E\left[\int_{t_0}^r\|G(u(\xi))\|_{\mathcal L_2(U;H)}^2\dd\xi\right]
&\leq 2\int_{t_0}^r\left(a+b\mathbb E[\|u(\xi)\|_H^2]\right)\dd\xi\leq 2(a+bc_4)(r-t_0).
\end{align*}
Moreover, by the Young inequality and \eqref{ineq of uniform moment estimates} we obtain
\begin{align*}
4\mathbb E\left[\int_{t_0}^r|(f,u(\xi))_{L^2(\mathcal O)}|\dd\xi\right]
&\leq 2\int_{t_0}^r\left(\|f\|_{L^2(\mathcal O)}^2
+\mathbb E[\|u(\xi)\|_H^2]\right)\dd\xi\leq 2\left(\|f\|_{L^2(\mathcal O)}^2+c_4\right)(r-t_0).
\end{align*}
Taking expectations and combining the above estimates we obtain
\begin{equation}\label{ineq of energy on time intervals}
\mathbb E\left[\sup_{\rho\in [t_0, r]}\|u(\rho)\|_H^2
+\int_{t_0}^r\|u(\xi)\|_V^2\dd \xi\right]\leq c_8(r-t_0),
\end{equation}
where $c_8>0$ depends only on $p$, $\nu$, $\lambda$, $a$, $b$ and $f$ but not on $R$, $L$, $u_0$ or $t$. For each fixed $u_0\in H$ and $T>0$, the same arguments on $[0,T]$ gives
\begin{equation}\label{ineq of finite time energy}
\mathbb E\left[\sup_{0\leq r\leq T}\|u(r)\|_H^2\right]
\leq c_9(1+\|u_0\|_H^2)<\infty,
\end{equation}
where $c_9>0$ depends only on $T$, $a$, $b$ and $f$ but not on $u_0$.

Choosing $r=t_0+1$ in \eqref{ineq of energy on time intervals} we have
\begin{align}\label{ineq of integral of V norm on unit interval}
\int_{t_0}^{t_0+1}\mathbb E[\|u(\xi)\|_V^2]\dd \xi
&=\mathbb E\left[\int_{t_0}^{t_0+1}\|u(\xi)\|_V^2\dd \xi\right]
\leq c_8.
\end{align}
Hence, we infer there exists $s\in[t_0,t_0+1]=[t-L-1,t-L]$ which is independent of $\omega\in\Omega$ such that
\begin{align*}
\mathbb E[\|u(s)\|_V^2]\leq c_8.
\end{align*}
We choose $c_5=c_8$. This proves \eqref{ineq of uniform V norm at s}. In particular, $u(s)\in V$,  $\mathbb P$-a.s.

We next prove \eqref{ineq of uniform estimates in probability}. 
For simplify notations, we write
\[
X(r):=\|u(r)\|_H^2,\qquad Y(r):=\|u(r)\|_V^2,\qquad Z(r):=\|Au(r)\|_H^2,
\]
where $r\in [s,t]$. Since $u(s)$ is $\mathcal F_s$-measurable and satisfies \eqref{ineq of uniform V norm at s}, it follows from Lemma \ref{lemma of well-posedness in V} that
$$u\in C([s,t]; V)\cap L^2(s,t; D(A)),~ \mathbb P-{\rm a.s.}$$
Then, we can apply the It\^o formula to $Y(r)$ and obtain
\begin{align*}
\dd Y(r)+2\nu Z(r)\dd r
&=-2(B(u(r),u(r)),Au(r))_{L^2(\mathcal O)}\dd r+2(f,Au(r))_{L^2(\mathcal O)}\dd r\\
&\quad+\|G(u(r))\|_{\mathcal L_2(U;V)}^2\dd r+\dd M_Y(r),
\end{align*}
where
\[
M_Y(r):=2\int_s^r(A^{1/2}G(u(\xi))\dd W_\xi,A^{1/2}u(\xi))_{L^2(\mathcal O)}.
\]
For the nonlinear term we obtain
\begin{align*}
2|(B(u(r),u(r)),Au(r))_{L^2(\mathcal O)}|
&\leq 2c_{10}\|u(r)\|_H^{1/2}\|u(r)\|_V\|Au(r)\|_H^{3/2}\\
&\leq\frac{\nu}{2}\|Au(r)\|_H^{2}+c_{11}\|u(r)\|_H^{2}\|u(r)\|^4_V,
\end{align*}
where $c_{11}>0$ depends only on $\nu$.
For the external force term we have
\[
2|(f,Au(r))_{L^2(\mathcal O)}|\leq\frac{\nu}{2}\|Au(r)\|_H^{2}+\frac{2}{\nu}\|f\|_{L^2(\mathcal O)}^2.
\]
Moreover, by \eqref{linear growth of G in V} we have
\[
\|G(u(r))\|_{\mathcal L_2(U;V)}^2\leq c_{12}(1+\|u(r)\|_{V}^2).
\]
Combining the above estimates and using these notations we obtain
\begin{align}\label{u1}
\dd Y(r)+\nu Z(r)\dd r \leq c_{13}(1+Y(r)+X(r)Y(r)^2)\dd r+\dd M_Y(r),
\end{align}
where $c_{13}>0$ depends only on $\nu$, $c_{11}$, $c_{12}$ and $f$ but not on $R$, $L$, $u_0$, $s$ or $t$. Furthermore, we apply the It\^o formula to $\log(1+Y(r))$ and obtain
\begin{align}\label{u2}
\dd\log(1+Y(r)) =\frac{\dd Y(r)}{1+Y(r)}- \frac{\dd \langle M_Y\rangle(r)}{2(1+Y(r))^2}.
\end{align}
By the fact $\frac{XY^2}{1+Y}\leq XY$, \eqref{u1} and \eqref{u2} we obtain
\begin{equation}\label{ineq of logarithmic V-energy}
\dd\log(1+Y(r))+\frac{\nu Z(r)}{1+Y(r)}\dd r \leq c_{13}(1+X(r)Y(r))\dd r+\dd N(r),
\end{equation}
where
\[
N(r):=\int_s^r\frac{1}{1+Y(\xi)}\dd M_Y(\xi).
\]
Integrating \eqref{ineq of logarithmic V-energy} from $s$ to $r\in[s,t]$ we obtain
\begin{align*}
&\log(1+Y(r))+\nu\int_s^r\frac{Z(\xi)}{1+Y(\xi)}\dd\xi\\
&\leq\log(1+Y(s))+c_{13}(L+1)+c_{13}\int_s^t X(\xi)Y(\xi)\dd\xi +\sup_{s\leq\xi\leq t}|N(\xi)|.
\end{align*}
Consequently, we have
\begin{align*}
&\sup_{s\leq r\leq t}\log(1+Y(r)) +\int_s^t\frac{Z(r)}{1+Y(r)}\dd r\\
&\leq\left(1+\frac{1}{\nu}\right) \left(\log(1+Y(s))+c_{13}(L+1) +c_{13}\int_s^t X(r)Y(r)\dd r +\sup_{s\leq r\leq t}|N(r)|\right).
\end{align*}
By the BDG inequality and (H.3) we obtain
\begin{align}\label{estimate of N}
\mathbb E\left[\sup_{s\leq r\leq t}|N(r)|^2\right]&\leq c_{14}\mathbb E\int_s^t\frac{Y(r)\|G(u(r))\|_{\mathcal L_2(U;V)}^2}{(1+Y(r))^2}dr\nonumber\\
&\leq c_{14}(t-s)\leq c_{14}(L+1),
\end{align}
where $c_{14}>0$ is independent of $R$, $L$, $u_0$, $s$ and $t$. Moreover, for every $J_1>0$, by the Markov inequality and \eqref{ineq of energy on time intervals} we obtain
\begin{equation}\label{ineq of bdd in prob of int XY}
\begin{aligned}
\mathbb P\left(\int_s^t X(r)Y(r)\dd r\geq J_1\right)
&\leq\mathbb P\left(\sup_{s\leq r\leq t}X(r)\geq\sqrt{J_1}\right) +\mathbb P\left(\int_s^t Y(r)\dd r\geq\sqrt {J_1}\right)\\
&\leq\frac{1}{\sqrt{J_1}}\mathbb E\left[\sup_{s\leq r\leq t}X(r) +\int_s^t Y(r)\dd r\right]\\
&\leq\frac{c_8(L+1)}{\sqrt{J_1}}.
\end{aligned}
\end{equation}
By the Chebyshev inequality, \eqref{ineq of uniform V norm at s}, \eqref{estimate of N} and \eqref{ineq of bdd in prob of int XY} we have
\begin{align}\label{u3}
&\mathbb P\left( \sup_{s\leq r\leq t}\log(1+Y(r)) +\int_s^t \frac{Z(r)}{1+Y(r)}\dd r\geq J_1 \right)\nonumber\\
&\leq \mathbb P\left(\left(1+\frac{1}{\nu}\right) \left(\log(1+Y(s))+c_{13}(L+1) +c_{13}\int_s^t X(r)Y(r)\dd r +\sup_{s\leq r\leq t}|N(r)|\right)\geq J_1 \right)\nonumber\\
&\leq \mathbb P\left(\left(1+\frac{1}{\nu}\right) \left(\log(1+Y(s))+c_{13}(L+1)  +\sup_{s\leq r\leq t}|N(r)|\right)\geq \frac{J_1}{2} \right)\nonumber\\
&\quad+\mathbb P\left(\left(1+\frac{1}{\nu}\right) \left(c_{13}\int_s^t X(r)Y(r)\dd r \right)\geq \frac{J_1}{2} \right)\nonumber\\
&\leq \frac{2}{J_1}\left(1+\frac{1}{\nu}\right) \mathbb E\left[\log(1+Y(s))+c_{13}(L+1)  +\sup_{s\leq r\leq t}|N(r)|\right]\nonumber\\
&\quad+\mathbb P\left(\left(1+\frac{1}{\nu}\right) \left(c_{13}\int_s^t X(r)Y(r)\dd r \right)\geq \frac{J_1}{2} \right)\nonumber\\
&\leq \frac{c_8(L+1)\sqrt{2c_{13}(1+\frac{1}{\nu})}}{\sqrt{J_1}}+\frac{2}{J_1}\left(1+\frac{1}{\nu}\right)\left(c_5+c_{13}(L+1)+\sqrt{c_{14}(L+1)}\right).
\end{align}
Consequently, by \eqref{u3} we have for every $L\geq1$ and $\gamma\in(0,1)$, there exists a constant $J_1=J_1(L,\gamma)>0$ independent of $R$, $u_0$, $s$ and $t$ such that
\[
\mathbb P\left( \sup_{s\leq r\leq t}\log(1+Y(r)) +\int_s^t \frac{Z(r)}{1+Y(r)}\dd r\geq J_1 \right)\leq  \gamma.
\]

On the event
\[
\left\{\sup_{s\leq r\leq t}\log(1+Y(r)) +\int_s^t\frac{Z(r)}{1+Y(r)}\dd r<J_1\right\},
\]
we have
\[
\sup_{s\leq r\leq t}Y(r) =\exp\left(\sup_{s\leq r\leq t}\log(1+Y(r))\right)-1 <e^{J_1}-1,
\]
and
\begin{align*}
\int_s^t Z(r)\dd r
&=\int_s^t(1+Y(r))\frac{Z(r)}{1+Y(r)}\dd r\leq\left(1+\sup_{s\leq r\leq t}Y(r)\right)
\int_s^t\frac{Z(r)}{1+Y(r)}\dd r<J_1e^{J_1}.
\end{align*}
Moreover, by the Poincar\'e inequality we have
\begin{align*}
\sup_{s\leq r\leq t}(X(r)+Y(r))
&\leq\left(1+\frac{1}{\lambda}\right)\sup_{s\leq r\leq t}Y(r)<\left(1+\frac{1}{\lambda}\right)(e^{J_1}-1).
\end{align*}
Choosing
\[
J=\left(1+\frac{1}{\lambda}\right)(e^{J_1}-1)+J_1e^{J_1},
\]
we obtain
\[
\mathbb P\left(
\sup_{s\leq r\leq t}\left(\|u(r)\|_H^2+\|u(r)\|_V^2\right)
+\int_s^t\|Au(r)\|_H^2\dd r\geq J
\right)\leq\gamma,
\]
where $J=J(L,\gamma)>0$ is independent of $R$, $u_0$, $s$ and $t$. This proves \eqref{ineq of uniform estimates in probability} and completes the proof.
\end{proof}

\noindent\textbf{2.2. Construction of the Stream Function.} In this part, we construct a divergence-free test function by means of the scalar stream function and derive a localized estimate for the noise coefficient.

Let $\psi:\mathbb R\to[0,1]$ be a smooth function satisfying
\begin{align*}
\psi(s)=
\begin{cases}
0,&|s|\leq\tfrac12;\\
1,&|s|\geq1.
\end{cases}
\end{align*}
For $k\geq1$, let $\psi_k(x)=\psi(x_1/k)$. Since $0\leq\psi_k\leq1$ and $\psi_k=1$ on $\mathcal O\setminus\mathcal O_k$, we have for every $u\in H$
\begin{align}\label{ineq of why only need to estimate H-energy of psi_ku}
\int_{\mathcal O\setminus\mathcal O_k}|u(x)|^2\dd x\leq\|\psi_k u\|_{L^2(\mathcal O)}^2\leq\|u\|_H^2.
\end{align}

For $u=(u_1,u_2)\in V$, let $\widetilde u(x_1,x_2)=\int_0^{x_2}u_1(x_1,y)\dd y$ and $\nabla^\perp=(\partial_2,-\partial_1)$. By the boundary condition we have
\begin{align*}
\partial_2\widetilde u=u_1,\qquad
\partial_1\widetilde u(x_1,x_2)=-\int_0^{x_2}\partial_2u_2(x_1,y)\dd y=-u_2(x_1,x_2).
\end{align*}
Thus $u=\nabla^\perp\widetilde u$ and $\|\nabla\widetilde u\|_{L^2(\mathcal O)}=\|u\|_H$. By definition, $\widetilde u(x_1,0)=0$. Let $g(x_1)=\widetilde u(x_1,d)$. Then
\begin{align*}
g'(x_1)=-\int_0^d\partial_2u_2(x_1,y)\dd y=u_2(x_1,0)-u_2(x_1,d)=0.
\end{align*}
Since $\|g\|_{L^2(\mathbb R)}\leq\sqrt{d}\|u_1\|_{L^2(\mathcal O)}$, we have $g=0$. Hence $\widetilde u=0$ on $\partial\mathcal O$. By the one-dimensional Poincar\'e inequality on $(0,d)$ we obtain
\begin{align*}
\|\widetilde u\|_{L^2(\mathcal O)}\leq\lambda^{-1/2}\|\partial_2\widetilde u\|_{L^2(\mathcal O)}\leq\lambda^{-1/2}\|u\|_H,
\end{align*}
where $\lambda=\frac{\pi^2}{d^2}$.

Let $v_k=\nabla^\perp(\psi_k^2\widetilde u)$. Then
\begin{align*}
v_k=\psi_k^2u+\widetilde u\nabla^\perp(\psi_k^2)=\psi_k^2u+(0,-\widetilde u\partial_1(\psi_k^2)).
\end{align*}
Since $\psi_k(x)=\psi(x_1/k)$, we have for $j=1,2$
\begin{align*}
\|\partial_1^j(\psi_k^2)\|_{L^\infty(\mathcal O)}
=\frac{1}{k^j}\|(\psi^2)^{(j)}\|_{L^\infty(\mathbb R)}
\leq\frac{c_{15}}{k^j},
\end{align*}
where $c_{15}:=\max_{j=1,2}\|(\psi^2)^{(j)}\|_{L^\infty(\mathbb R)}$ depends only on $\psi$ but not on $u$ or $k$. Hence for every $k\geq1$ we obtain
\begin{align}
\|v_k-\psi_k^2u\|_{L^2(\mathcal O)}+\|\nabla(v_k-\psi_k^2u)\|_{L^2(\mathcal O)}\nonumber
&\leq\frac{c_{15}}{k}\|\widetilde u\|_{L^2(\mathcal O)}+\frac{c_{15}}{k}\|\nabla\widetilde u\|_{L^2(\mathcal O)}+\frac{c_{15}}{k^2}\|\widetilde u\|_{L^2(\mathcal O)}\nonumber\\
&\leq\frac{c_{15}}{k}\left(1+\frac{1}{\sqrt{\lambda}}+\frac{1}{k\sqrt{\lambda}}\right)\|u\|_H\leq\frac{c_{16}}{k}\|u\|_H,\label{ineq of solenoidal cutoff}
\end{align}
where $c_{16}$ depends only on $\lambda$ and $\psi$ but not on $u$ or $k$.

Since $\psi_k^2\widetilde u\in H_0^1(\mathcal O)$, we have $v_k\in H$. Moreover, since both $u$ and $\widetilde u$ vanish on $\partial\mathcal O$, we have $v_k\in H_0^1(\mathcal O)$. Thus $v_k\in V$.

To estimate the It\^o correction term in the localized energy identity below, we first give the following lemma.
\begin{lemma}\label{lemma of H3}
Assume that \textup{(H.3)} holds. Then there exist a constant $b_{\mathrm{loc}}\in[0,2\nu\lambda)$ and a sequence of nonnegative numbers $\{\theta_k\}_{k\geq1}$ with $\theta_k\to0$ as $k\to\infty$ such that for every $u\in H$ and $k\geq1$
\begin{equation}\label{ineq of truncated noise}
\|\psi_k G(u)\|_{\mathcal L_2(U;L^2(\mathcal O))}^2\leq b_{\mathrm{loc}}\|\psi_k u\|_{L^2(\mathcal O)}^2+\theta_k.
\end{equation}
\end{lemma}
\begin{proof}
By \textup{(H.3)} and the Young inequality we have for every $\delta>0$
\begin{align*}
\|\psi_k G(u)\|_{\mathcal L_2(U;L^2(\mathcal O))}^2
&=\int_{\mathcal O}\psi_k^2(x)\sum_{j=1}^{\infty}|(G(u)e_j)(x)|^2\dd x\\
&\leq\int_{\mathcal O}\psi_k^2(x)\bigl(h(x)+\ell|u(x)|\bigr)^2\dd x\\
&\leq(1+\delta)\ell^2\|\psi_k u\|_{L^2(\mathcal O)}^2+(1+C_\delta)\|\psi_k h\|_{L^2(\mathcal O)}^2.
\end{align*}
Since $\ell^2<2\nu\lambda$, we may choose $\delta>0$ depending only on $\nu$, $\lambda$ and $\ell$ such that $(1+\delta)\ell^2<2\nu\lambda$. Set
\[
b_{\mathrm{loc}}=(1+\delta)\ell^2,\qquad
\theta_k=(1+C_\delta)\|\psi_k h\|_{L^2(\mathcal O)}^2.
\]
Then \eqref{ineq of truncated noise} holds, where $b_{\mathrm{loc}}$ depends only on $\nu$, $\lambda$ and $\ell$, while $\theta_k$ depends only on $\nu$, $\lambda$, $\ell$, $h$, $\psi$ and $k$. Since $0\leq\psi_k\leq1$, $\psi_k(x)=0$ for $|x_1|\leq k/2$ and $h\in L^2(\mathcal O)$, we obtain
\[
0\leq\theta_k\leq(1+C_\delta)\int_{\mathcal O\cap\{|x_1|>k/2\}}|h(x)|^2\dd x
\longrightarrow0\quad\text{as }k\to\infty.
\]
This completes the proof.
\end{proof}

\begin{proof}[\normalfont\bfseries 2.3. Proof of Theorem~\ref{theorem of tail-estimate}]

Assume that either \textup{(H.1)} holds with $Q\in\mathcal L_2(U;V)$ or both \textup{(H.2)} and \textup{(H.3)} hold. Fix $R>0$, $L\geq1$, $u_0\in H$ with $\|u_0\|_H\leq R$ and $t\geq T_0(R)+L+1$. Let $s\in[t-L-1,t-L]$ be the initial time given by Lemma~\ref{lemma of uniform estimates in probability}. For $v\in D(A)$, let $\mathcal D(v)=-\nu Av-B(v,v)+Pf$. By \eqref{ineq of uniform V norm at s} and Lemma~\ref{lemma of well-posedness in V} we have
\begin{align*}
u\in C([s,t];V)\cap L^2(s,t;D(A)),\qquad \mathcal D(u)\in L^2(s,t;H),\quad\mathbb P\text{-a.s.}
\end{align*}

We denote by $\nabla_F$ the Fr\'echet derivative. For $v\in H$, let $\Psi_k(v)=\|\psi_k v\|_{L^2(\mathcal O)}^2$. Since $0\leq\psi_k\leq1$, we have $\Psi_k\in C^2(H;\mathbb R)$ and for every $g_1,g_2\in H$
\begin{align*}
\nabla_F\Psi_k(v)[g_1]&=2(\psi_k^2v,g_1)_{L^2(\mathcal O)}=2(P(\psi_k^2v),g_1)_H,
\end{align*}
and
\begin{align*}
\nabla_F^2\Psi_k(v)[g_1,g_2]&=2(\psi_k g_1,\psi_kg_2)_{L^2(\mathcal O)}.
\end{align*} 
Applying the It\^o formula to $\Psi_k(u(r))$ in $H$ on $[s,t]$ we obtain
\begin{align*}
\dd\Psi_k(u(r))
&=2\bigl(P(\psi_k^2u(r)),\mathcal D(u(r))\bigr)_H\dd r+\sum_{j=1}^{\infty}\|\psi_k G(u(r))e_j\|_{L^2(\mathcal O)}^2\dd r\\
&\quad+2\bigl(G(u(r))\dd W_r,P(\psi_k^2u(r))\bigr)_H.
\end{align*}
Since $\mathcal D(u(r))\in H$ for a.e.~$r\in[s,t]$ and $G(u(r))e_j\in H$ for every $j\geq1$, we have
\begin{align*}
\bigl(P(\psi_k^2u(r)),\mathcal D(u(r))\bigr)_H&=\bigl(\psi_k^2u(r),\mathcal D(u(r))\bigr)_{L^2(\mathcal O)},\\
\bigl(P(\psi_k^2u(r)),G(u(r))e_j\bigr)_H&=\bigl(\psi_k u(r),\psi_k G(u(r))e_j\bigr)_{L^2(\mathcal O)}.
\end{align*}
Therefore, we obtain
\begin{align}
\dd\|\psi_k u(r)\|_{L^2(\mathcal O)}^2=2\bigl(\mathcal D(u(r)),\psi_k^2u(r)\bigr)_{L^2(\mathcal O)}\dd r+\|\psi_k G(u(r))\|_{\mathcal L_2(U;L^2(\mathcal O))}^2\dd r+\dd M_k(r),\label{identity of localized energy}
\end{align}
where
\begin{align*}
M_k(r)=2\int_s^r\bigl(\psi_k G(u(\xi))\dd W_\xi,\psi_k u(\xi)\bigr)_{L^2(\mathcal O)}.
\end{align*}

Since $v_k(r)=\nabla^\perp(\psi_k^2\widetilde u(r))\in V$, we have 
\begin{align*}
\bigl(\mathcal D(u(r)),\psi_k^2u(r)\bigr)_{L^2(\mathcal O)}
&=(\mathcal D(u(r)),v_k(r))_H-\bigl(\mathcal D(u(r)),v_k(r)-\psi_k^2u(r)\bigr)_{L^2(\mathcal O)}\\
&=-\nu(\nabla u(r),\nabla v_k(r))_{L^2(\mathcal O)}-b(u(r),u(r),v_k(r))+(f,v_k(r))_{L^2(\mathcal O)}\\
&\quad-\bigl(\mathcal D(u(r)),v_k(r)-\psi_k^2u(r)\bigr)_{L^2(\mathcal O)}.
\end{align*}
By \eqref{ineq of solenoidal cutoff} we have
\begin{align}
\left|\bigl(\mathcal D(u(r)),v_k(r)-\psi_k^2u(r)\bigr)_{L^2(\mathcal O)}\right|\nonumber
&\leq\|\mathcal D(u(r))\|_H\|v_k(r)-\psi_k^2u(r)\|_{L^2(\mathcal O)}\nonumber\\
&\leq\frac{c_{16}}{k}\|u(r)\|_H\|\mathcal D(u(r))\|_H,\label{D(u),v_k-psi_k^2 u}
\end{align}
where $c_{16}$ depends only on $\lambda$ and $\psi$ but not on $R$, $L$, $u_0$, $s$, $t$ or $k$.

For the viscous term, by the definition of $v_k$ we obtain for every $k\geq1$
\begin{align*}
-2\nu(\nabla u(r),\nabla v_k(r))_{L^2(\mathcal O)}
&=-2\nu\int_{\mathcal O}\nabla u(r)\cdot \nabla\bigl(\psi_k^2u(r)+\widetilde u(r)\nabla^\perp(\psi_k^2)\bigr)\dd x\\
&=-2\nu\|\psi_k\nabla u(r)\|_{L^2(\mathcal O)}^2
-2\nu\int_{\mathcal O}\partial_1(\psi_k^2)u(r)\cdot\partial_1u(r)\dd x\\
&\quad+2\nu\int_{\mathcal O}\nabla u_2(r)\cdot\nabla\bigl(\widetilde u(r)\partial_1(\psi_k^2)\bigr)\dd x\\
&=-2\nu\|\psi_k\nabla u(r)\|_{L^2(\mathcal O)}^2
-2\nu\int_{\mathcal O}\partial_1(\psi_k^2)u(r)\cdot\partial_1u(r)\dd x\\
&\quad+2\nu\int_{\mathcal O}\partial_1(\psi_k^2)\nabla u_2(r)\cdot\nabla\widetilde u(r)\dd x+2\nu\int_{\mathcal O}\partial_1^2(\psi_k^2)\widetilde u(r)\partial_1u_2(r)\dd x.
\end{align*}
Since $\partial_2\psi_k=0$, by the Poincar\'e inequality we obtain
\begin{align*}
-2\nu\|\psi_k\nabla u(r)\|_{L^2(\mathcal O)}^2
&\leq-2\nu\|\partial_2(\psi_k u(r))\|_{L^2(\mathcal O)}^2\leq-2\nu\lambda\|\psi_k u(r)\|_{L^2(\mathcal O)}^2.
\end{align*}
By the H\"older inequality we obtain
\begin{align*}
2\nu\left|\int_{\mathcal O}\partial_1(\psi_k^2)u(r)\cdot\partial_1u(r)\dd x\right|
&\leq2\nu\|\partial_1(\psi_k^2)\|_{L^\infty(\mathcal O)}
\|u(r)\|_H\|\partial_1u(r)\|_{L^2(\mathcal O)}\\
&\leq\frac{2\nu c_{15}}{k}\|u(r)\|_H\|u(r)\|_V\\
&=\frac{c_{17,1}}{k}\|u(r)\|_H\|u(r)\|_V,
\end{align*}
where $c_{17,1}=2\nu c_{15}$ depends only on $\nu$ and $\psi$ but not on $R$, $L$, $u_0$, $s$, $t$, $r$ or $k$.
Similarly, since $\|\nabla\widetilde u(r)\|_{L^2(\mathcal O)}=\|u(r)\|_H$, by the H\"older inequality we obtain
\begin{align*}
2\nu\left|\int_{\mathcal O}\partial_1(\psi_k^2)\nabla u_2(r)\cdot\nabla\widetilde u(r)\dd x\right|
&\leq2\nu\|\partial_1(\psi_k^2)\|_{L^\infty(\mathcal O)}
\|\nabla u_2(r)\|_{L^2(\mathcal O)}\|\nabla\widetilde u(r)\|_{L^2(\mathcal O)}\\
&\leq\frac{c_{17,1}}{k}\|u(r)\|_H\|u(r)\|_V.
\end{align*}
By the H\"older inequality and the Poincar\'e inequality we obtain
\begin{align*}
2\nu\left|\int_{\mathcal O}\partial_1^2(\psi_k^2)\widetilde u(r)\partial_1u_2(r)\dd x\right|
&\leq2\nu\|\partial_1^2(\psi_k^2)\|_{L^\infty(\mathcal O)}
\|\widetilde u(r)\|_{L^2(\mathcal O)}\|\partial_1u_2(r)\|_{L^2(\mathcal O)}\\
&\leq\frac{2\nu c_{15}}{k^2\sqrt{\lambda}}\|u(r)\|_H\|u(r)\|_V=\frac{c_{17,2}}{k^2}\|u(r)\|_H\|u(r)\|_V,
\end{align*}
where $c_{17,2}=2\nu c_{15}/\sqrt{\lambda}$ depends only on $\nu$, $\lambda$ and $\psi$ but not on $R$, $L$, $u_0$, $s$, $t$, $r$ or $k$. Since $k\geq1$, combining the above estimates we obtain
\begin{align}
-2\nu(\nabla u(r),\nabla v_k(r))_{L^2(\mathcal O)}\nonumber
&\leq-2\nu\lambda\|\psi_k u(r)\|_{L^2(\mathcal O)}^2
+\left(\frac{2c_{17,1}}{k}+\frac{c_{17,2}}{k^2}\right)\|u(r)\|_H\|u(r)\|_V\nonumber\\
&\leq-2\nu\lambda\|\psi_k u(r)\|_{L^2(\mathcal O)}^2
+\frac{c_{17}}{k}\|u(r)\|_H\|u(r)\|_V,
\label{ineq of localized viscous term}
\end{align}
where $c_{17}=2c_{17,1}+c_{17,2}$ depends only on $\nu$, $\lambda$ and $\psi$ but not on $R$, $L$, $u_0$, $s$, $t$, $r$ or $k$.

For the convection term, integration by parts gives that for every $k\geq1$
\begin{align*}
b(u(r),u(r),v_k(r))
&=\int_{\mathcal O}(u(r)\cdot\nabla)u(r)\cdot\bigl(\psi_k^2u(r)+\widetilde u(r)\nabla^\perp(\psi_k^2)\bigr)\dd x\\
&=\int_{\mathcal O}\psi_k^2(u(r)\cdot\nabla)u(r)\cdot u(r)\dd x+\int_{\mathcal O}(u(r)\cdot\nabla)u(r)\cdot(v_k(r)-\psi_k^2u(r))\dd x\\
&=-\frac12\int_{\mathcal O}|u(r)|^2u(r)\cdot\nabla(\psi_k^2)\dd x-\int_{\mathcal O}(u(r)\otimes u(r))\cdot\nabla(v_k(r)-\psi_k^2u(r))\dd x.
\end{align*}
By the H\"older inequality and the interpolation inequality we obtain
\begin{align*}
\frac12\left|\int_{\mathcal O}|u(r)|^2u(r)\cdot\nabla(\psi_k^2)\dd x\right|
&\leq\frac12\|\nabla(\psi_k^2)\|_{L^\infty(\mathcal O)}
\|u(r)\|_{L^4(\mathcal O)}^2\|u(r)\|_H\\
&\leq\frac{c_{15}}{2k}\|u(r)\|_{L^4(\mathcal O)}^2\|u(r)\|_H\\
&\leq\frac{c_{18}}{k}\|u(r)\|_H^2\|u(r)\|_V,
\end{align*}
where $c_{18}>0$ depends only on $\psi$ but not on $R$, $L$, $u_0$, $s$, $t$, $r$ or $k$. Similarly, by the H\"older inequality, the interpolation inequality and \eqref{ineq of solenoidal cutoff} we obtain
\begin{align*}
\left|\int_{\mathcal O}(u(r)\otimes u(r))\cdot\nabla(v_k(r)-\psi_k^2u(r))\dd x\right|
&\leq\|u(r)\|_{L^4(\mathcal O)}^2
\|\nabla(v_k(r)-\psi_k^2u(r))\|_{L^2(\mathcal O)}\\
&\leq\frac{c_{16}}{k}\|u(r)\|_{L^4(\mathcal O)}^2\|u(r)\|_H\\
&\leq\frac{c_{19}}{k}\|u(r)\|_H^2\|u(r)\|_V,
\end{align*}
where $c_{19}>0$ depends only on $\lambda$ and $\psi$ but not on $R$, $L$, $u_0$, $s$, $t$, $r$ or $k$. Combining the above estimates we obtain
\begin{align}\label{ineq of localized convection}
|b(u(r),u(r),v_k(r))|
\leq\frac{c_{20}}{k}\|u(r)\|_H^2\|u(r)\|_V,
\end{align}
where $c_{20}=c_{18}+c_{19}$ depends only on $\lambda$ and $\psi$ but not on $R$, $L$, $u_0$, $s$, $t$, $r$ or $k$.

For the forcing term, by the definition of $v_k$ we have for every $k\geq1$
\begin{align*}
2(f,v_k(r))_{L^2(\mathcal O)}
&=2(f,\psi_k^2u(r))_{L^2(\mathcal O)}
+2(f,v_k(r)-\psi_k^2u(r))_{L^2(\mathcal O)}\\
&=2(\psi_k f,\psi_k u(r))_{L^2(\mathcal O)}
+2\bigl(f,\widetilde u(r)\nabla^\perp(\psi_k^2)\bigr)_{L^2(\mathcal O)}.
\end{align*}
By the H\"older inequality and the Young inequality we obtain for every $\delta>0$
\begin{align*}
2|(\psi_k f,\psi_k u(r))_{L^2(\mathcal O)}|
&\leq2\|\psi_k f\|_{L^2(\mathcal O)}\|\psi_k u(r)\|_{L^2(\mathcal O)}\\
&\leq\delta\|\psi_k u(r)\|_{L^2(\mathcal O)}^2
+C_\delta\|\psi_k f\|_{L^2(\mathcal O)}^2.
\end{align*}
By the H\"older inequality and \eqref{ineq of solenoidal cutoff} we obtain
\begin{align*}
2\left|\bigl(f,\widetilde u(r)\nabla^\perp(\psi_k^2)\bigr)_{L^2(\mathcal O)}\right|
&\leq2\|f\|_{L^2(\mathcal O)}\|v_k(r)-\psi_k^2u(r)\|_{L^2(\mathcal O)}\\
&\leq\frac{2c_{16}}{k}\|f\|_{L^2(\mathcal O)}\|u(r)\|_H.
\end{align*}
Combining the above estimates we obtain for every $\delta>0$
\begin{align}\label{ineq of localized forcing}
2(f,v_k(r))_{L^2(\mathcal O)}
\leq\delta\|\psi_k u(r)\|_{L^2(\mathcal O)}^2
+C_\delta\|\psi_k f\|_{L^2(\mathcal O)}^2
+\frac{2c_{16}}{k}\|f\|_{L^2(\mathcal O)}\|u(r)\|_H.
\end{align}

Substituting \eqref{D(u),v_k-psi_k^2 u}--\eqref{ineq of localized forcing} into \eqref{identity of localized energy}, using the Young inequality we obtain for every $\delta\in(0,2\nu\lambda)$ and every $k\geq1$
\begin{align}
&\dd\|\psi_k u(r)\|_{L^2(\mathcal O)}^2+(2\nu\lambda-\delta)\|\psi_k u(r)\|_{L^2(\mathcal O)}^2\dd r\nonumber\\
&\leq\left(\|\psi_k G(u(r))\|_{\mathcal L_2(U;L^2(\mathcal O))}^2
+C_\delta\|\psi_k f\|_{L^2(\mathcal O)}^2\right)\dd r\nonumber\\
&\quad+\frac{c_{21}}{k}\left(1+\|u(r)\|_H^4+\|u(r)\|_V^2
+\|u(r)\|_H\|\mathcal D(u(r))\|_H+\|f\|_{L^2(\mathcal O)}^2\right)\dd r+\dd M_k(r),
\label{diff ineq of H-energy of psi_k u}
\end{align}
where $c_{21}>0$ depends only on $\nu$, $\lambda$ and $\psi$ but not on $\delta$, $f$, $G$, $R$, $L$, $u_0$, $s$, $t$, $r$ or $k$.

Let $\gamma\in(0,1)$. By Lemma~\ref{lemma of uniform estimates in probability} we may choose $J=J(L,\gamma)>0$ sufficiently large such that \eqref{ineq of uniform estimates in probability} holds. Define the stopping time
\begin{align*}
\tau:=\inf\left\{r\in[s,t]:\sup_{s\leq\xi\leq r}\bigl(\|u(\xi)\|_H^2+\|u(\xi)\|_V^2\bigr)
+\int_s^r\|Au(\xi)\|_H^2\dd\xi\geq J\right\}\wedge t.
\end{align*}
For $v\in D(A)$, let
\begin{align*}
\mathcal R(v):=1+\|v\|_H^4+\|v\|_V^2+\|v\|_H\|\mathcal D(v)\|_H+\|f\|_{L^2(\mathcal O)}^2.
\end{align*}
We next show that the integral of $\mathcal R(u(r))$ over $[s,\tau]$ is uniformly bounded.
By the definition of $\tau$ we have on $\{\tau>s\}$
\begin{align}\label{stopped H and V-energy leq J}
\sup_{s\leq r\leq\tau}\bigl(\|u(r)\|_H^2+\|u(r)\|_V^2\bigr)
+\int_s^\tau\|Au(r)\|_H^2\dd r\leq J.
\end{align}
By \eqref{stopped H and V-energy leq J} and the interpolation inequality we obtain on $\{\tau>s\}$
\begin{align*}
&\|u(r)\|_H\|\mathcal D(u(r))\|_H\\
&\leq\|u(r)\|_H\bigl(\nu\|Au(r)\|_H+\|B(u(r),u(r))\|_H+\|f\|_{L^2(\mathcal O)}\bigr)\\
&\leq\nu\|u(r)\|_H\|Au(r)\|_H
+c_{10}\|u(r)\|_H^{3/2}\|u(r)\|_V\|Au(r)\|_H^{1/2}
+\|u(r)\|_H\|f\|_{L^2(\mathcal O)}\\
&\leq\nu J^{1/2}\|Au(r)\|_H+c_{10}J^{5/4}\|Au(r)\|_H^{1/2}
+J^{1/2}\|f\|_{L^2(\mathcal O)}.
\end{align*}
Since $\tau-s\leq t-s\leq L+1$, by \eqref{stopped H and V-energy leq J} and the H\"older inequality we obtain on $\{\tau>s\}$
\begin{align*}
\int_s^\tau\|Au(r)\|_H\dd r
\leq(\tau-s)^{1/2}\left(\int_s^\tau\|Au(r)\|_H^2\dd r\right)^{1/2}\leq(L+1)^{1/2}J^{1/2},
\end{align*}
and
\begin{align*}
\int_s^\tau\|Au(r)\|_H^{1/2}\dd r
\leq(\tau-s)^{3/4}\left(\int_s^\tau\|Au(r)\|_H^2\dd r\right)^{1/4}\leq(L+1)^{3/4}J^{1/4}.
\end{align*}
Combining the above estimates we obtain on $\{\tau>s\}$
\begin{align*}
\int_s^\tau\mathcal R(u(r))\dd r
&\leq(\tau-s)\bigl(1+J^2+J+\|f\|_{L^2(\mathcal O)}^2\bigr)
+\int_s^\tau\|u(r)\|_H\|\mathcal D(u(r))\|_H\dd r\\
&\leq(\tau-s)\bigl(1+J^2+J+\|f\|_{L^2(\mathcal O)}^2+J^{1/2}\|f\|_{L^2(\mathcal O)}\bigr)\\
&\quad+\nu J^{1/2}\int_s^\tau\|Au(r)\|_H\dd r
+c_{10}J^{5/4}\int_s^\tau\|Au(r)\|_H^{1/2}\dd r\\
&\leq(L+1)\bigl(1+J^2+J+\|f\|_{L^2(\mathcal O)}^2+J^{1/2}\|f\|_{L^2(\mathcal O)}\bigr)\\
&\quad+\nu(L+1)^{1/2}J+c_{10}(L+1)^{3/4}J^{3/2}=c_{22}.
\end{align*}
Therefore, we obtain
\begin{align}\label{ineq of stopped R}
\int_s^\tau\mathcal R(u(r))\dd r\leq c_{22},\quad\mathbb P\text{-a.s.},
\end{align}
where $c_{22}>0$ depends only on $L$, $J$, $\nu$, $c_{10}$ and $f$ but not on $R$, $u_0$, $s$, $t$ or $k$.

\medskip
\noindent\textbf{Proof of Theorem~1.2~\textup{(i)}.} Assume that \textup{(H.1)} holds. We prove \eqref{ineq of end-tail estimate} in two steps.

\medskip
\noindent\textbf{Step 1.} We first assume that $Q\in\mathcal L_2(U;V)$. Let $q_k=\|\psi_k Q\|_{\mathcal L_2(U;L^2(\mathcal O))}^2$. By the Tonelli theorem we have
\begin{align*}
\|\psi_k Q\|_{\mathcal L_2(U;L^2(\mathcal O))}^2
=\sum_{j=1}^{\infty}\|\psi_k Qe_j\|_{L^2(\mathcal O)}^2=\int_{\mathcal O}\psi_k^2(x)\sum_{j=1}^{\infty}|(Qe_j)(x)|^2\dd x.
\end{align*}
Since $Q\in\mathcal L_2(U;H)$ and $f\in L^2(\mathcal O)$, we have
\begin{align*}
\int_{\mathcal O}\left(\sum_{j=1}^{\infty}|(Qe_j)(x)|^2+|f(x)|^2\right)\dd x
=\|Q\|_{\mathcal L_2(U;H)}^2+\|f\|_{L^2(\mathcal O)}^2<\infty.
\end{align*}
Since $0\leq\psi_k\leq1$ and $\psi_k(x)\to0$ as $k\to\infty$ for every $x\in\mathcal O$, by the dominated convergence theorem we obtain
\begin{align}\label{limit of additive noise and forcing tails}
q_k+\|\psi_k f\|_{L^2(\mathcal O)}^2\longrightarrow0\quad\text{as }k\to\infty.
\end{align}
Here $q_k$ depends only on $Q$, $\psi$ and $k$ but not on $R$, $L$, $\gamma$, $u_0$, $s$ or $t$.

Taking $\delta=\nu\lambda$ in \eqref{diff ineq of H-energy of psi_k u} and using \textup{(H.1)} we obtain
\begin{align}
&\dd\|\psi_k u(r)\|_{L^2(\mathcal O)}^2+\nu\lambda\|\psi_k u(r)\|_{L^2(\mathcal O)}^2\dd r \nonumber
\\&\leq\left(q_k+\frac{1}{\nu\lambda}\|\psi_k f\|_{L^2(\mathcal O)}^2
+\frac{c_{21}}{k}\mathcal R(u(r))\right)\dd r+\dd M_k(r).\label{diff ineq of localized energy for (i) additive noise}
\end{align}
Multiplying \eqref{diff ineq of localized energy for (i) additive noise} by $e^{\nu\lambda(r-t)}$ and integrating from $s$ to $\tau$ we obtain
\begin{align}
e^{\nu\lambda(\tau-t)}\|\psi_k u(\tau)\|_{L^2(\mathcal O)}^2\nonumber
&\leq e^{\nu\lambda(s-t)}\|\psi_k u(s)\|_{L^2(\mathcal O)}^2
+\left(q_k+\frac{1}{\nu\lambda}\|\psi_k f\|_{L^2(\mathcal O)}^2\right)
\int_s^\tau e^{\nu\lambda(r-t)}\dd r\nonumber\\
&\quad+\frac{c_{21}}{k}\int_s^\tau e^{\nu\lambda(r-t)}\mathcal R(u(r))\dd r
+\int_s^\tau e^{\nu\lambda(r-t)}\dd M_k(r).
\label{ineq of int of factor with H-energy of psi_k u}
\end{align}
We first show that the last term in \eqref{ineq of int of factor with H-energy of psi_k u} has zero expectation. Since $s\geq T_0(R)$, by the H\"older inequality and \eqref{ineq of uniform moment estimates} we have for every $r\in[s,t]$
\begin{align*}
\mathbb E\left[\|u(r)\|_H^2\right]
\leq\left(\mathbb E\left[\|u(r)\|_H^p\right]\right)^{2/p}\leq c_4^{2/p}.
\end{align*}
Let $\langle M_k\rangle$ denote the quadratic variation of $M_k$. By the Cauchy--Schwarz inequality and the fact that $t-s\leq L+1$ we obtain
\begin{align*}
\mathbb E\left[\langle M_k\rangle_\tau\right]
&=4\mathbb E\left[\int_s^\tau\sum_{j=1}^{\infty}
\left|(\psi_k u(r),\psi_k Qe_j)_{L^2(\mathcal O)}\right|^2\dd r\right]\\
&\leq4q_k\mathbb E\left[\int_s^\tau\|\psi_k u(r)\|_{L^2(\mathcal O)}^2\dd r\right]\\
&\leq4q_k\int_s^t\mathbb E\left[\|u(r)\|_H^2\right]\dd r\\
&\leq4c_4^{2/p}q_k(L+1)<\infty.
\end{align*}
Since $e^{\nu\lambda(r-t)}\leq1$ for every $r\in[s,t]$, we have
\begin{align*}
\mathbb E\left[\int_s^\tau e^{\nu\lambda(r-t)}\dd M_k(r)\right]=0.
\end{align*}
Therefore, taking expectations in \eqref{ineq of int of factor with H-energy of psi_k u} and using \eqref{ineq of stopped R} and the fact that $t-s\geq L$ we obtain
\begin{align}
\mathbb E\left[\|\psi_k u(t)\|_{L^2(\mathcal O)}^2\mathbf 1_{\{\tau=t\}}\right] \nonumber
&\leq \mathbb E\left[e^{\nu\lambda(\tau-t)}\|\psi_k u(\tau)\|_{L^2(\mathcal O)}^2\right] \nonumber\\
& \leq  e^{-\nu\lambda L}\mathbb E\left[\|u(s)\|_H^2\right]
+\left(q_k+\frac{1}{\nu\lambda}\|\psi_k f\|_{L^2(\mathcal O)}^2\right)
\int_s^t e^{\nu\lambda(r-t)}\dd r\nonumber\\
& \quad+ \frac{c_{21}}{k}\mathbb E\left[\int_s^\tau\mathcal R(u(r))\dd r\right]\nonumber\\
&\leq c_4^{2/p}e^{-\nu\lambda L}+\frac{q_k}{\nu\lambda}
+\frac{1}{\nu^2\lambda^2}\|\psi_k f\|_{L^2(\mathcal O)}^2+\frac{c_{21}c_{22}}{k}.
\label{ineq of localized energy on the event tau=t}
\end{align}
On $\{\tau<t\}$, by the H\"older inequality, \eqref{ineq of uniform moment estimates}, \eqref{ineq of uniform estimates in probability} and the definition of $\tau$ we obtain
\begin{align}
&\mathbb E\left[\|\psi_k u(t)\|_{L^2(\mathcal O)}^2\mathbf 1_{\{\tau<t\}}\right] \leq\mathbb E\left[\|u(t)\|_H^2\mathbf 1_{\{\tau<t\}}\right] \nonumber\\
&\leq\left(\mathbb E\left[\|u(t)\|_H^p\right]\right)^{2/p}
\mathbb P(\tau<t)^{1-2/p} \leq c_4^{2/p}\gamma^{1-2/p}.
\label{ineq of localized energy on the event tau<t}
\end{align}
Combining the above two estimates we obtain
\begin{align}
&\mathbb E\left[\|\psi_k u(t)\|_{L^2(\mathcal O)}^2\right]\nonumber\\
&=\mathbb E\left[\|\psi_k u(t)\|_{L^2(\mathcal O)}^2\mathbf 1_{\{\tau=t\}}\right]
+\mathbb E\left[\|\psi_k u(t)\|_{L^2(\mathcal O)}^2\mathbf 1_{\{\tau<t\}}\right]\nonumber\\
&\leq c_4^{2/p}e^{-\nu\lambda L}+c_4^{2/p}\gamma^{1-2/p}
+\frac{c_{21}c_{22}}{k}+\frac{q_k}{\nu\lambda}
+\frac{1}{\nu^2\lambda^2}\|\psi_k f\|_{L^2(\mathcal O)}^2.
\label{ineq of tail estimate for smooth additive noise}
\end{align}

Let $\varepsilon>0$. We first choose $L=L(\varepsilon)\geq1$ sufficiently large such that
\begin{align*}
c_4^{2/p}e^{-\nu\lambda L}<\frac{\varepsilon}{4}.
\end{align*}
With $L$ fixed, since $p>2$, we then choose $\gamma=\gamma(\varepsilon)\in(0,1)$ sufficiently small such that
\begin{align*}
c_4^{2/p}\gamma^{1-2/p}<\frac{\varepsilon}{4}.
\end{align*}
For the above choices of $L$ and $\gamma$, by Lemma~\ref{lemma of uniform estimates in probability} we may choose $J=J(L,\gamma)>0$ sufficiently large such that \eqref{ineq of uniform estimates in probability} holds. Since both $L$ and $\gamma$ depend only on $\varepsilon$, so does $J$. Consequently, by the definition of $c_{22}$ in \eqref{ineq of stopped R} we see that $c_{22}$ depends only on $\varepsilon$ but not on $R$, $u_0$, $s$, $t$ or $k$.

With $L$, $\gamma$ and $J$ fixed, by \eqref{limit of additive noise and forcing tails} we may choose $K=K(\varepsilon)\geq1$ sufficiently large such that for every $k\geq K$
\begin{align*}
\frac{c_{21}c_{22}}{k}<\frac{\varepsilon}{4},\qquad
\frac{q_k}{\nu\lambda}+\frac{1}{\nu^2\lambda^2}\|\psi_k f\|_{L^2(\mathcal O)}^2
<\frac{\varepsilon}{4}.
\end{align*}
Note that $K$ depends only on $\varepsilon$ but not on $R$, $u_0$, $s$ or $t$.

Taking $T=T_0(R)+L(\varepsilon)+1$ and using \eqref{ineq of why only need to estimate H-energy of psi_ku} and \eqref{ineq of tail estimate for smooth additive noise} we obtain for every $k\geq K$
\begin{align*}
\sup_{\substack{u_0\in H\\\|u_0\|_H\leq R}}\sup_{t\geq T}
\mathbb E\left[\int_{\mathcal O\setminus\mathcal O_k}|u(t,x;u_0)|^2\dd x\right]<\varepsilon.
\end{align*}
Since $T_0$ depends only on $R$ and $L$ depends only on $\varepsilon$, we have $T=T(R,\varepsilon)$. This proves \eqref{ineq of end-tail estimate} for $Q\in\mathcal L_2(U;V)$.

\medskip
\noindent\textbf{Step 2.} We now prove \eqref{ineq of end-tail estimate} for $Q\in\mathcal L_2(U;H)$. To this end, we approximate $Q$ in $\mathcal L_2(U;H)$ by a sequence of operators $\{Q_n\}_{n\geq1}\subset\mathcal L_2(U;V)$ and then apply the argument in Step~1.

Since $V$ is dense in $H$, for every $n\geq1$ and $1\leq j\leq n$ we may choose $Q_ne_j\in V$ such that
\begin{align*}
\|Q_ne_j-Qe_j\|_H\leq\frac{1}{n}.
\end{align*}
Set $Q_ne_j=0$ for $j>n$. Then we have $Q_n\in\mathcal L_2(U;V)$. Moreover, we obtain
\begin{align}
\|Q_n-Q\|_{\mathcal L_2(U;H)}^2
&=\sum_{j=1}^{\infty}\|Q_ne_j-Qe_j\|_H^2\nonumber\\
&=\sum_{j=1}^n\|Q_ne_j-Qe_j\|_H^2+\sum_{j=n+1}^{\infty}\|Qe_j\|_H^2\nonumber\\
&\leq\frac{1}{n}+\sum_{j=n+1}^{\infty}\|Qe_j\|_H^2\longrightarrow0\quad\text{as }n\to\infty.
\label{approximation of additive noise}
\end{align}
By the choice of $Q_n$ we also have
\begin{align}
\|Q_n\|_{\mathcal L_2(U;H)}^2
&\leq2\sum_{j=1}^n\|Qe_j\|_H^2+2\sum_{j=1}^n\|Q_ne_j-Qe_j\|_H^2\nonumber\\
&\leq2\|Q\|_{\mathcal L_2(U;H)}^2+\frac{2}{n}\leq c_{23},
\label{ineq of uniform bound for Qn}
\end{align}
where $c_{23}=2(1+\|Q\|_{\mathcal L_2(U;H)}^2)$ depends only on $Q$ but not on $n$.

Fix $R>0$, $L\geq1$, $u_0\in H$ with $\|u_0\|_H\leq R$ and $t\geq T_0(R)+L+1$. Set $t_0=t-L-1$. Let $u$ be the solution of \eqref{euqation of SNS} with initial value $u(t_0)$. For every $n\geq1$, let $u_n$ be the solution of the following equations:
\begin{align}\label{equation of additive approximation}
\begin{cases}
\dd u_n(r)+\bigl(\nu Au_n(r)+B(u_n(r),u_n(r))\bigr)\dd r=Pf\dd r+Q_n\dd W_r, & r\in[t_0,t],\\
u_n(t_0)=u(t_0).
\end{cases}
\end{align}

Since $t_0\geq T_0(R)$, by \eqref{ineq of uniform moment estimates} we have
$\mathbb E\left[\|u(t_0)\|_H^p\right]\leq c_4.$
By \eqref{ineq of uniform bound for Qn} and the same argument for $u_n$ in the proof of Lemma~\ref{lemma of pth moment estimates}, there exists $p>2$ such that
\begin{align}
\sup_{n\geq1}\sup_{t_0\leq r\leq t}\mathbb E\left[\|u_n(r)\|_H^p\right]\leq\mathbb E\left[\|u(t_0)\|_H^p\right]+c_2\leq c_{24},
\label{ineq of uniform pth moments for additive approximations}
\end{align}
where $c_{24}$ depends only on $p$, $\nu$, $\lambda$, $Q$ and $f$ but not on $n$, $R$, $L$, $u_0$, $t_0$ or $t$.

Applying \eqref{int of identity of H-energy} to $u$ and $u_n$ on $[t_0,r]$ and arguing as in the proof of \eqref{ineq of energy on time intervals} by using \eqref{ineq of uniform bound for Qn} and \eqref{ineq of uniform pth moments for additive approximations} we obtain for every $r\in[t_0,t]$
\begin{align}
\mathbb E\left[\sup_{t_0\leq\xi\leq r}\|u(\xi)\|_H^2+\int_{t_0}^r\|u(\xi)\|_V^2\dd\xi\right]\nonumber
&+\sup_{n\geq1}\mathbb E\left[\sup_{t_0\leq\xi\leq r}\|u_n(\xi)\|_H^2+\int_{t_0}^r\|u_n(\xi)\|_V^2\dd\xi\right]\nonumber\\
&\leq c_{25}(1+r-t_0),
\label{ineq of energy for u and un}
\end{align}
where $c_{25}>0$ depends only on $p$, $\nu$, $\lambda$, $Q$ and $f$ but not on $n$, $R$, $L$, $u_0$, $t_0$, $r$ or $t$.

Set $w=u-u_n$. Then $w$ satisfies 
\begin{align*}
\begin{cases}
\dd w(r)+\bigl(\nu Aw(r)+B(w(r),u(r))+B(u_n(r),w(r))\bigr)\dd r=(Q-Q_n)\dd W_r,\quad r\in[t_0,t],\\
w(t_0)=0.
\end{cases}
\end{align*}
Applying the It\^o formula to $\|w(r)\|_H^2$ we obtain
\begin{align*}
\dd\|w(r)\|_H^2+2\nu\|w(r)\|_V^2\dd r
&=-2b(w(r),u(r),w(r))\dd r+\|Q-Q_n\|_{\mathcal L_2(U;H)}^2\dd r\\
&\quad+2\bigl((Q-Q_n)\dd W_r,  w(r)\bigr)_H.
\end{align*}
By the H\"older inequality, the interpolation inequality and the Young inequality we obtain
\begin{align}\label{ineq of convection term for w}
2|b(w(r),u(r),w(r))|
&\leq2\|w(r)\|_{L^4(\mathcal O)}^2\|\nabla u(r)\|_{L^2(\mathcal O)}\nonumber\\
&\leq2\sqrt{2}\|w(r)\|_H\|w(r)\|_V\|u(r)\|_V\nonumber\\
&\leq\nu\|w(r)\|_V^2+c_{\nu}\|u(r)\|_V^2\|w(r)\|_H^2.
\end{align}
Therefore, we obtain
\begin{align}
&\dd\|w(r)\|_H^2+\nu\|w(r)\|_V^2\dd r\nonumber\\
&\leq c_{\nu}\|u(r)\|_V^2\|w(r)\|_H^2\dd r+\|Q-Q_n\|_{\mathcal L_2(U;H)}^2\dd r
+2\bigl((Q-Q_n)\dd W_r,  w(r)\bigr)_H.
\label{diff ineq of additive approximation error}
\end{align}
To control the first term on the right-hand side of \eqref{diff ineq of additive approximation error}, we introduce a stopping time. For any $M>0$, let
\begin{align*}
\zeta_M:=\inf\left\{r\in[t_0,t]:\int_{t_0}^r\|u(\xi)\|_V^2\dd\xi\geq M\right\}\wedge t,
\end{align*}
and
\begin{align*}
I(r)=\exp\left(-c_{\nu}\int_{t_0}^r\|u(\xi)\|_V^2\dd\xi\right),\qquad r\in[t_0,t].
\end{align*}
Multiplying \eqref{diff ineq of additive approximation error} by $I(r)$, integrating from $t_0$ to $\zeta_M$ and using $w(t_0)=0$ we obtain
\begin{align}
&I(\zeta_M)\|w(\zeta_M)\|_H^2+\nu\int_{t_0}^{\zeta_M}I(r)\|w(r)\|_V^2\dd r\nonumber\\
&\leq\|Q-Q_n\|_{\mathcal L_2(U;H)}^2\int_{t_0}^{\zeta_M}I(r)\dd r
+2\int_{t_0}^{\zeta_M}I(r)\bigl((Q-Q_n)\dd W_r,  w(r)\bigr)_H.
\label{ineq of int for factor with w}
\end{align}
We  show that the last term in \eqref{ineq of int for factor with w} has zero expectation. Since $0<I(r)\leq1$ and $t-t_0=L+1$, by \eqref{ineq of uniform pth moments for additive approximations} we obtain
\begin{align*}
\mathbb E\left[\int_{t_0}^{\zeta_M}I(r)^2\|(Q-Q_n)^*w(r)\|_U^2\dd r\right]
&\leq\|Q-Q_n\|_{\mathcal L_2(U;H)}^2\int_{t_0}^t\mathbb E\left[\|w(r)\|_H^2\right]\dd r\\
&\leq c_{26}(L+1)\|Q-Q_n\|_{\mathcal L_2(U;H)}^2<\infty,
\end{align*}
where $c_{26}$ depends only on $p$, $\nu$, $\lambda$, $Q$ and $f$ but not on $n$, $R$, $L$, $M$, $u_0$, $t_0$ or $t$. Hence
\begin{align*}
\mathbb E\left[\int_{t_0}^{\zeta_M}I(r)\bigl((Q-Q_n)\dd W_r,  w(r)\bigr)_H\right]=0.
\end{align*}
Taking expectations in \eqref{ineq of int for factor with w} we obtain
\begin{align*}
\mathbb E\left[I(\zeta_M)\|w(\zeta_M)\|_H^2\right]
\leq(L+1)\|Q-Q_n\|_{\mathcal L_2(U;H)}^2.
\end{align*}

On $\{\zeta_M=t\}$ we have $\int_{t_0}^t\|u(r)\|_V^2\dd r\leq M$ and hence $I(t)\geq e^{-c_{\nu}M}$. Thus we obtain
\begin{align}
\mathbb E\left[\|w(t)\|_H^2\mathbf 1_{\{\zeta_M=t\}}\right]
\leq e^{c_{\nu}M}\mathbb E\left[I(\zeta_M)\|w(\zeta_M)\|_H^2\right]\leq(L+1)e^{c_{\nu}M}\|Q-Q_n\|_{\mathcal L_2(U;H)}^2.
\label{ineq of additive approximation error on the event zeta M=t}
\end{align}
By the definition of $\zeta_M$, the Markov inequality and \eqref{ineq of energy for u and un} we obtain
\begin{align*}
\mathbb P(\zeta_M<t)
\leq\mathbb P\left(\int_{t_0}^t\|u(r)\|_V^2\dd r\geq M\right)\leq\frac{1}{M}\mathbb E\left[\int_{t_0}^t\|u(r)\|_V^2\dd r\right]
\leq\frac{c_{25}(L+2)}{M}.
\end{align*}
Therefore, by \eqref{ineq of uniform pth moments for additive approximations} we obtain
\begin{align}
\mathbb E\left[\|w(t)\|_H^2\mathbf 1_{\{\zeta_M<t\}}\right]
&\leq\left(\mathbb E\left[\|w(t)\|_H^p\right]\right)^{2/p}
\mathbb P(\zeta_M<t)^{1-2/p}\leq c_{26}\left(\frac{c_{25}(L+2)}{M}\right)^{1-2/p}.
\label{ineq of additive approximation error on the event zeta M<t}
\end{align}
Combining \eqref{ineq of additive approximation error on the event zeta M=t} and \eqref{ineq of additive approximation error on the event zeta M<t} we obtain
\begin{align}
\mathbb E\left[\|u(t)-u_n(t)\|_H^2\right]
\leq(L+1)e^{c_{\nu}M}\|Q-Q_n\|_{\mathcal L_2(U;H)}^2+c_{26}\left(\frac{c_{25}(L+2)}{M}\right)^{1-2/p}.
\label{ineq of additive approximation error}
\end{align}

We next estimate $\mathbb E[\|\psi_k u_n(t)\|_{L^2(\mathcal O)}^2]$. For every $n\geq1$ we have $Q_n\in\mathcal L_2(U;V)$. Similar to \eqref{ineq of integral of V norm on unit interval},  taking $r=t_0+1$ in \eqref{ineq of energy for u and un} we obtain for every $n\geq1$
\begin{align*}
\int_{t_0}^{t_0+1}\mathbb E[\|u_n(r)\|_V^2]\dd r
&=\mathbb E\left[\int_{t_0}^{t_0+1}\|u_n(r)\|_V^2\dd r\right]
\leq2c_{25}.
\end{align*}
Hence we can choose a sequence of deterministic times $\{s_n\}_{n\geq1}\subset(t_0,t_0+1)$ such that for every $n\geq1$
\begin{align*}
\mathbb E[\|u_n(s_n)\|_V^2]\leq2c_{25},\qquad L\leq t-s_n\leq L+1.
\end{align*}
Since $Q_n\in\mathcal L_2(U;V)$, by Lemma~\ref{lemma of well-posedness in V} we obtain for every $n\geq1$
\begin{align}\label{regularity of additive approximations in V}
u_n\in C([s_n,t];V)\cap L^2(s_n,t;D(A)),\qquad
\mathcal D(u_n)\in L^2(s_n,t;H),\quad\mathbb P\text{-a.s.}
\end{align}
Similar to \eqref{ineq of uniform estimates in probability}, using \eqref{ineq of uniform pth moments for additive approximations}, \eqref{ineq of energy for u and un} and \eqref{regularity of additive approximations in V} we obtain that for every $\gamma\in(0,1)$ there exists a sequence of positive constants $\{J_n\}_{n\geq1}$ with $J_n=J_n(L,\gamma)$ such that for every $n\geq1$
\begin{align}\label{ineq of uniform estimates in probability for additive approximations}
\mathbb P\left(\sup_{s_n\leq r\leq t}\bigl(\|u_n(r)\|_H^2+\|u_n(r)\|_V^2\bigr)
+\int_{s_n}^t\|Au_n(r)\|_H^2\dd r\geq J_n\right)\leq\gamma.
\end{align}
Here $J_n$ depends only on $L$, $\gamma$, $p$, $\nu$, $\lambda$, $f$, $Q$ and $\|Q_n\|_{\mathcal L_2(U;V)}$ but not on $R$, $M$, $u_0$, $t_0$, $s_n$, $t$ or $k$.

Let $q_{k,n}=\|\psi_k Q_n\|_{\mathcal L_2(U;L^2(\mathcal O))}^2$. Similar to \eqref{ineq of tail estimate for smooth additive noise} on $[s_n,t]$, using \eqref{ineq of uniform pth moments for additive approximations} and \eqref{ineq of uniform estimates in probability for additive approximations} we obtain
\begin{align}
\mathbb E\left[\|\psi_k u_n(t)\|_{L^2(\mathcal O)}^2\right]
&\leq c_{24}^{2/p}e^{-\nu\lambda L}+c_{24}^{2/p}\gamma^{1-2/p}+\frac{c_{21}c_{27}(n)}{k}\nonumber\\
&\quad+\frac{q_{k,n}}{\nu\lambda}+\frac{1}{\nu^2\lambda^2}\|\psi_k f\|_{L^2(\mathcal O)}^2,
\label{ineq of tail estimate for additive approximations}
\end{align}
where $c_{27}(n)$ depends only on $L$, $J_n$, $\nu$, $c_{10}$ and $f$ but not on $R$, $M$, $u_0$, $t_0$, $s_n$, $t$ or $k$. Its dependence on $n$ and $\gamma$ is through $J_n=J_n(L,\gamma)$. For each fixed $n$, by the dominated convergence theorem we have
\begin{align}
q_{k,n}+\|\psi_k f\|_{L^2(\mathcal O)}^2
&=\sum_{j=1}^n\|\psi_k Q_ne_j\|_{L^2(\mathcal O)}^2+\|\psi_k f\|_{L^2(\mathcal O)}^2\nonumber\\
&\longrightarrow0\quad\text{as }k\to\infty.
\label{limit of additive approximation and forcing tails}
\end{align}

Since $0\leq\psi_k\leq1$, by \eqref{ineq of additive approximation error} and \eqref{ineq of tail estimate for additive approximations} we obtain
\begin{align}
&\mathbb E\left[\|\psi_k u(t)\|_{L^2(\mathcal O)}^2\right]\nonumber\\
&\leq2\mathbb E\left[\|u(t)-u_n(t)\|_H^2\right]
+2\mathbb E\left[\|\psi_k u_n(t)\|_{L^2(\mathcal O)}^2\right]\nonumber\\
&\leq2c_{24}^{2/p}e^{-\nu\lambda L}
+2c_{26}\left(\frac{c_{25}(L+2)}{M}\right)^{1-2/p}
+2(L+1)e^{c_{\nu}M}\|Q-Q_n\|_{\mathcal L_2(U;H)}^2\nonumber\\
&\quad+2c_{24}^{2/p}\gamma^{1-2/p}+\frac{2c_{21}c_{27}(n)}{k}
+\frac{2q_{k,n}}{\nu\lambda}+\frac{2}{\nu^2\lambda^2}\|\psi_k f\|_{L^2(\mathcal O)}^2.
\label{ineq of tail estimate for general additive noise}
\end{align}

Let $\varepsilon>0$. As in Step~1, we first choose $L=L(\varepsilon)\geq1$ sufficiently large such that
\begin{align*}
2c_{24}^{2/p}e^{-\nu\lambda L}<\frac{\varepsilon}{6}.
\end{align*}
With $L$ fixed, since $p>2$, we may choose $M=M(L,\varepsilon)>0$ sufficiently large such that
\begin{align*}
2c_{26}\left(\frac{c_{25}(L+2)}{M}\right)^{1-2/p}<\frac{\varepsilon}{6}.
\end{align*}
With $L$ and $M$ fixed, by \eqref{approximation of additive noise} we may choose $n=n(L,M,\varepsilon)$ sufficiently large such that
\begin{align*}
2(L+1)e^{c_\nu M}\|Q-Q_n\|_{\mathcal L_2(U;H)}^2<\frac{\varepsilon}{6}.
\end{align*}
We then choose $\gamma=\gamma(\varepsilon)\in(0,1)$ sufficiently small such that
\begin{align*}
2c_{24}^{2/p}\gamma^{1-2/p}<\frac{\varepsilon}{6}.
\end{align*}
With $L$, $M$, $n$ and $\gamma$ fixed as above, both $J_n=J_n(L,\gamma)$ and $c_{27}(n)$ depend only on $\varepsilon$.
With the above parameters fixed, by \eqref{limit of additive approximation and forcing tails} we may choose $K=K(\varepsilon)\geq1$ sufficiently large such that for every $k\geq K$
\begin{align*}
\frac{2c_{21}c_{27}(n)}{k}<\frac{\varepsilon}{6},\qquad
\frac{2q_{k,n}}{\nu\lambda}+\frac{2}{\nu^2\lambda^2}\|\psi_k f\|_{L^2(\mathcal O)}^2<\frac{\varepsilon}{6}.
\end{align*}

Taking $T=T_0(R)+L(\varepsilon)+1$ and using \eqref{ineq of why only need to estimate H-energy of psi_ku}, \eqref{ineq of tail estimate for general additive noise} we obtain for every $\varepsilon>0$, $R>0$, there exist $K(\varepsilon)\geq 1$ and $T(R,\varepsilon)>0$ such that for all $k\geq K$
\begin{align*}
\sup_{\substack{u_0\in H\\\|u_0\|_H\leq R}}\sup_{t\geq T}
\mathbb E\left[\int_{\mathcal O\setminus\mathcal O_k}|u(t,x;u_0)|^2\dd x\right]<\varepsilon.
\end{align*}
This completes the proof of Theorem~1.2 \textup{(i)}.

\medskip
\noindent\textbf{Proof of Theorem~1.2~\textup{(ii)}.} Assume that both \textup{(H.2)} and \textup{(H.3)} hold.

Since $b_{\mathrm{loc}}<2\nu\lambda$,  by \eqref{ineq of truncated noise} and \eqref{diff ineq of H-energy of psi_k u}, taking $\delta=(2\nu\lambda-b_{\mathrm{loc}})/2$ we obtain
\begin{align}
&\dd\|\psi_k u(r)\|_{L^2(\mathcal O)}^2
+c_{28}\|\psi_k u(r)\|_{L^2(\mathcal O)}^2\dd r\nonumber\\
&\leq\left(\theta_k+c_\nu\|\psi_k f\|_{L^2(\mathcal O)}^2
+\frac{c_{21}}{k}\mathcal R(u(r))\right)\dd r+\dd M_k(r),
\label{diff ineq of localized energy for multiplicative noise}
\end{align}
where $c_{28}=(2\nu\lambda-b_{\mathrm{loc}})/2>0$. Multiplying \eqref{diff ineq of localized energy for multiplicative noise} by $e^{c_{28}(r-t)}$ and integrating from $s$ to $\tau$ we obtain
\begin{align}
e^{c_{28}(\tau-t)}\|\psi_k u(\tau)\|_{L^2(\mathcal O)}^2\nonumber
&\leq e^{c_{28}(s-t)}\|\psi_k u(s)\|_{L^2(\mathcal O)}^2
+\left(\theta_k+c_\nu\|\psi_k f\|_{L^2(\mathcal O)}^2\right)
\int_s^\tau e^{c_{28}(r-t)}\dd r\nonumber\\
&\quad+\frac{c_{21}}{k}\int_s^\tau e^{c_{28}(r-t)}\mathcal R(u(r))\dd r
+\int_s^\tau e^{c_{28}(r-t)}\dd M_k(r).
\label{ineq of integrated localized energy for multiplicative noise}
\end{align}
Similar to \eqref{ineq of localized energy on the event tau=t}, using \eqref{linear growth of G in H}, \eqref{stopped H and V-energy leq J} we obtain that the last term in \eqref{ineq of integrated localized energy for multiplicative noise} has zero expectation.

We now estimate the energy on the event $\{\tau=t\}$. Since $s\geq T_0(R)$, by \eqref{ineq of uniform moment estimates}, \eqref{ineq of stopped R} and the fact that $t-s\geq L$, taking expectations in \eqref{ineq of integrated localized energy for multiplicative noise} we obtain
\begin{align}
\mathbb E\left[\|\psi_k u(t)\|_{L^2(\mathcal O)}^2\mathbf 1_{\{\tau=t\}}\right]\nonumber
&\leq\mathbb E\left[e^{c_{28}(\tau-t)}\|\psi_k u(\tau)\|_{L^2(\mathcal O)}^2\right]\nonumber\\
&\leq e^{-c_{28}L}\mathbb E\left[\|u(s)\|_H^2\right]
+\left(\theta_k+c_\nu\|\psi_k f\|_{L^2(\mathcal O)}^2\right)
\int_s^t e^{c_{28}(r-t)}\dd r\nonumber\\
&\quad+\frac{c_{21}}{k}\mathbb E\left[\int_s^\tau\mathcal R(u(r))\dd r\right]\nonumber\\
&\leq c_4^{2/p}e^{-c_{28}L}+\frac{\theta_k+c_\nu\|\psi_k f\|_{L^2(\mathcal O)}^2}{c_{28}}
+\frac{c_{21}c_{22}}{k}.
\label{ineq of localized energy for multiplicative noise on the event tau=t}
\end{align}
On $\{\tau<t\}$, by \eqref{ineq of uniform moment estimates}, \eqref{ineq of uniform estimates in probability} and the definition of $\tau$ we obtain
\begin{align}
\mathbb E\left[\|\psi_k u(t)\|_{L^2(\mathcal O)}^2\mathbf 1_{\{\tau<t\}}\right]\nonumber
&\leq\mathbb E\left[\|u(t)\|_H^2\mathbf 1_{\{\tau<t\}}\right]\nonumber\\
&\leq\left(\mathbb E\left[\|u(t)\|_H^p\right]\right)^{2/p}
\mathbb P(\tau<t)^{1-2/p}\nonumber\\
&\leq c_4^{2/p}\gamma^{1-2/p}.
\label{ineq of localized energy for multiplicative noise on the event tau<t}
\end{align}
Combining \eqref{ineq of localized energy for multiplicative noise on the event tau=t} and \eqref{ineq of localized energy for multiplicative noise on the event tau<t} we obtain
\begin{align}
\mathbb E\left[\|\psi_k u(t)\|_{L^2(\mathcal O)}^2\right]\nonumber
&=\mathbb E\left[\|\psi_k u(t)\|_{L^2(\mathcal O)}^2\mathbf 1_{\{\tau=t\}}\right]
+\mathbb E\left[\|\psi_k u(t)\|_{L^2(\mathcal O)}^2\mathbf 1_{\{\tau<t\}}\right]\nonumber\\
&\leq c_4^{2/p}e^{-c_{28}L}+c_4^{2/p}\gamma^{1-2/p}
+\frac{c_{21}c_{22}}{k}+\frac{\theta_k+c_\nu\|\psi_k f\|_{L^2(\mathcal O)}^2}{c_{28}}.
\label{ineq of tail estimate for multiplicative noise}
\end{align}

Let $\varepsilon>0$. Since $c_{28}>0$ and $p>2$, we may choose $L(\varepsilon)\geq1$ sufficiently large and $\gamma\in(0,1)$ sufficiently small such that
\begin{align*}
c_4^{2/p}e^{-c_{28}L}<\frac{\varepsilon}{4},\qquad
c_4^{2/p}\gamma^{1-2/p}<\frac{\varepsilon}{4}.
\end{align*}
By Lemma~\ref{lemma of H3} we have
\begin{align*}
\theta_k+c_\nu\|\psi_k f\|_{L^2(\mathcal O)}^2\longrightarrow0\quad\text{as }k\to\infty.
\end{align*}
With $L$ and $\gamma$ fixed, we may choose $K=K(\varepsilon)\geq1$ sufficiently large such that for every $k\geq K$
\begin{align*}
\frac{c_{21}c_{22}}{k}<\frac{\varepsilon}{4},\qquad
\frac{\theta_k+c_\nu\|\psi_k f\|_{L^2(\mathcal O)}^2}{c_{28}}<\frac{\varepsilon}{4}.
\end{align*}
For fixed $p$, $\nu$, $\lambda$, $\psi$, $G$, $h$, $\ell$ and $f$, the choices of $L$, $\gamma$ and $K$ depend only on $\varepsilon$ but not on $R$, $u_0$, $s$ or $t$.

Taking $T=T_0(R)+L+1$, using \eqref{ineq of why only need to estimate H-energy of psi_ku} and \eqref{ineq of tail estimate for multiplicative noise} we obtain for every $k\geq K$
\begin{align*}
\sup_{\substack{u_0\in H\\\|u_0\|_H\leq R}}\sup_{t\geq T}
\mathbb E\left[\int_{\mathcal O\setminus\mathcal O_k}|u(t,x;u_0)|^2\dd x\right]<\varepsilon,
\end{align*}
where $T=T(R,\varepsilon)$ depends on $R$ and $\varepsilon$ but not on $u_0$ or $k$. This completes the proof.
\end{proof}

\section{Limiting behavior of invariant measures}\label{Limiting behav ior of invariant measures}

In this section, we use the uniform tail-ends estimates to prove Theorems~\ref{theorem of stability of invariant measures} and~\ref{theorem of Wasserstein convergence of invariant measures}. We first introduce several necessary estimates.

\begin{lemma}\label{lemma of uniform energy for noise intensities}
Assume that either \textup{(H.1)}  holds or both \textup{(H.2)} and \textup{(H.3)} hold. For every $R>0$, there exists $T=T(R)>0$ such that for every $u_0\in H$ with $\|u_0\|_H\leq R$,  $\eta\in[0,1]$ and  $t\geq T$, we have
\begin{flalign}
&\textup{(i)}\quad \mathbb E\left[\|u^\eta(t;u_0)\|_H^2\right]+\int_0^t e^{r-t}\mathbb E\left[\|u^\eta(r;u_0)\|_{V}^2\right]\dd r\leq C, &&\label{ineq of exponentially weighted energy for noise intensities}\\
&\textup{(ii)}\quad \frac{1}{t}\int_0^t\mathbb E\left[\|u^\eta(r;u_0)\|_{V}^2\right]\dd r\leq C, &&\label{ineq of time averaged energy for noise intensities}
\end{flalign}
where $C$ is independent of $R$, $u_0$, $\eta$ and $t$, and $T(R)$ is independent of $\eta$.
\end{lemma}

\begin{proof} We only give the proof for the case of multiplicative noise.
Let $u_0\in H$ and $\eta\in[0,1]$, $r\in [0,t]$ and denote $u^\eta(r)=u^\eta(r;u_0)$ for short. Applying the It\^o formula to $\|u^\eta(r)\|^2_H$ in \eqref{SNS with noise intensity} and by the Young inequality, \textup{(H.3)} and the Poincar\'e inequality  we obtain
\begin{equation*}
\begin{aligned}
\dd\|u^\eta(r)\|_H^2
&=\left(-2\nu\|u^\eta(r)\|_V^2+2(Pf,u^\eta(r))_H+\eta^2\|G(u^\eta(r))\|_{\mathcal L_2(U;H)}^2\right)\dd r+2\eta\left(G(u^\eta(r))\dd W_r, u^\eta(r)\right)_H\\
&\leq\left(-2\nu\|u^\eta(r)\|_V^2+2\|f\|_{L^2({\mathcal{O})}}\|u^\eta(r)\|_H+\eta^2(a+b\|u^\eta(r)\|_H^2)\right)\dd r+\dd M^\eta(r)\\
&\leq\left(-2\nu\|u^\eta(r)\|_V^2+\varepsilon\|u^\eta(r)\|_H^2+C_\varepsilon\|f\|^2_{L^2({\mathcal{O})}}+\eta^2b\|u^\eta(r)\|_H^2+\eta^2a\right)\dd r+\dd M^\eta(r)\\
&\leq\left(-\frac{2\nu\lambda-\varepsilon-\eta^2b}{\lambda}\|u^\eta(r)\|_V^2+\eta^2a+C_\varepsilon\|f\|_{L^2({\mathcal{O})}}\right)\dd r+\dd M^\eta(r),
\end{aligned}
\end{equation*}
where we denote the martingale term by 
\[M^\eta(r)=2\eta\int_0^r\left(G(u^\eta(s))\dd W_s, u^\eta(s)\right)_H.
\]
Since $b<2\nu\lambda$ and $\eta\leq 1$, we can take $\varepsilon$ small enough such that $\frac{2\nu\lambda-\varepsilon-\eta^2b}{\lambda}>0$. Therefore, there exist  constants $c_1=c_1(\nu,\lambda,b)\in (0,1]$ and $c_2=c_2(\nu,\lambda,b,a,f)>0$ such that 
\begin{equation}\label{ineq of unweighted energy for noise intensities}
\dd\|u^\eta(r)\|_H^2+c_1\|u^\eta(r)\|_V^2\dd r\leq c_2\dd r+\dd M^\eta_r.
\end{equation}
Let $\alpha>0$. Multiplying \eqref{ineq of unweighted energy for noise intensities} by $e^{\alpha r}$ and integrating over $[0,t]$ we obtain
\begin{align*}
&e^{\alpha t}\|u^\eta(t)\|_H^2
+c_1\int_0^t e^{\alpha r}\|u^\eta(r)\|_V^2\dd r\\
&\leq\|u_0\|_H^2+\frac{c_2}{\alpha}(e^{\alpha t}-1)
+\alpha\int_0^t e^{\alpha r}\|u^\eta(r)\|_H^2\dd r
+\int_0^t e^{\alpha r}\dd M^\eta(r).
\end{align*}
By the Poincar\'e inequality we have
\begin{align*}
\alpha\int_0^t e^{\alpha r}\|u^\eta(r)\|_H^2\dd r
&\leq\frac{\alpha}{\lambda}\int_0^t e^{\alpha r}\|u^\eta(r)\|_V^2\dd r.
\end{align*}
Taking $\alpha=\min\{1,c_1\lambda/2\}$ we have $c_1-\alpha/\lambda\geq c_1/2$. Hence taking expectations on both sides and multiplying by $e^{-\alpha t}$ we obtain
\begin{align}\label{ineq of exponentially weighted V energy for noise intensities}
&\mathbb E\left[\|u^\eta(t)\|_H^2\right]
+\frac{c_1}{2}\int_0^t e^{-\alpha(t-r)}\mathbb E\left[\|u^\eta(r)\|_V^2\right]\dd r\nonumber\\
&\leq e^{-\alpha t}\|u_0\|_H^2
+\frac{c_2}{\alpha}(1-e^{-\alpha t}).
\end{align}
Since $0<\alpha\leq1$, we have $e^{r-t}\leq e^{-\alpha(t-r)}$ for $0\leq r\leq t$. For every $R>0$, take $T_1(R)=\alpha^{-1}\log(1+R^2)$. Then $e^{-\alpha t}\|u_0\|_H^2\leq1$ for all $\|u_0\|_H\leq R$ and $t\geq T_1(R)$. Hence by \eqref{ineq of exponentially weighted V energy for noise intensities} we obtain
\begin{align*}
\mathbb E\left[\|u^\eta(t)\|_H^2\right]+\int_0^t e^{r-t}\mathbb E\left[\|u^\eta(r)\|_V^2\right]\dd r\leq c_3,
\end{align*}
where $c_3=\frac{2}{c_1}\left(1+\frac{c_2}{\alpha}\right)$ depends only on $\nu$, $\lambda$, $b$, $a$ and $f$ but not on $R$, $u_0$, $\eta$ or $t$, while $T_1(R)$ is independent of $\eta$. This proves \eqref{ineq of exponentially weighted energy for noise intensities}.

Integrating \eqref{ineq of unweighted energy for noise intensities} over $[0,t]$ and taking expectation we obtain
\[
\mathbb E\left[\|u^\eta(t)\|_H^2\right]+c_1\int_0^t\mathbb E\left[\|u^\eta(r)\|_V^2\right]\dd r\leq\|u_0\|_H^2+c_2t.
\]
Therefore, we obtain for every $t>0$
\[
\frac{1}{t}\int_0^t\mathbb E\left[\|u^\eta(r)\|_V^2\right]\dd r\leq\frac{1}{c_1}\left(\frac{\|u_0\|_H^2}{t}+c_2\right)\leq\frac{1}{c_1}\left(\frac{R^2}{t}+c_2\right).
\]
Taking $T(R)=\max\{T_1(R),R^2\}$ we have for each $t\geq T(R)$
\[
\frac{1}{t}\int_0^t\mathbb E\left[\|u^\eta(r)\|_V^2\right]\dd r\leq c_4,
\]
where $c_4$ is independent of $R$, $u_0$, $\eta$ and $t$, while $T(R)$ is independent of $\eta$. This completes the proof.
\end{proof}

Since $\eta\in [0,1]$, we follow the argument as that of in Theorem \ref{theorem of tail-estimate} to obtain the following uniform tail-ends estimates for solutions $u^\eta$.
\begin{corollary}\label{lemma of uniform tails for noise intensities}
Assume that either \textup{(H.1)} holds or both \textup{(H.2)} and \textup{(H.3)} hold. Then for every $\delta>0$, $R>0$, there exist $K=K(\delta)\geq1$ and $T=T(R,\delta)>0$ such that for all $k\geq K$, the solutions $u^\eta$ satisfy
\begin{equation}\label{ineq of uniform tails for noise intensities}
\sup_{\eta\in[0,1]}\sup_{\substack{u_0\in H\\ \|u_0\|_H\leq R}}\sup_{t\geq T}\mathbb E\left[\int_{\mathcal O\setminus\mathcal O_k}|u^\eta(t,x;u_0)|^2\dd x\right]\leq\delta.
\end{equation}
\end{corollary}

With these estimates in hands, we prove the tightness of the union $\bigcup_{\eta\in[0,1]}\mathcal I^\eta$ in $H$.
\begin{lemma}\label{lemma of tightness of invariant measures}
Assume that either \textup{(H.1)} holds or both \textup{(H.2)} and \textup{(H.3)} hold. Then $\bigcup_{\eta\in[0,1]}\mathcal I^\eta$ is tight in $H$. That is, for every $\varepsilon\in(0,1)$, there exists a compact set $W^\varepsilon\subset H$ such that for every $\eta\in[0,1]$ and $\mu^\eta\in\mathcal I^\eta$, we have
\begin{equation}\label{ineq of tightness of invariant measures}
\mu^\eta(W^\varepsilon)\geq 1-\varepsilon.
\end{equation}
\end{lemma}
\begin{proof}
For $R>0$, let $B_R=\{u_0\in H:\|u_0\|_H\leq R\}$. By \eqref{ineq of time averaged energy for noise intensities} we have that there exists a constant $c_1>0$ such that for every $R>0$ and $t\geq T(R)$
\begin{equation}\label{ineq of time averaged H1 energy for noise intensities}
\begin{aligned}
\sup_{\eta\in[0,1]}\sup_{u_0\in B_R}\frac{1}{t}\int_0^t\mathbb E\left[\|u^\eta(r)\|_{V}^2\right]\dd r\leq c_1.
\end{aligned}
\end{equation}
For each $\varepsilon\in(0,1)$, $u_0\in H$  and $m\in\mathbb N_+$, by Corollary~\ref{lemma of uniform tails for noise intensities} with $\delta=\varepsilon 2^{-4m}$ we have that there exist constants $n_m=n_m(\varepsilon)$ and $T_2=T_2(u_0,\varepsilon,m)>0$ such that for all $t\geq T_2$, $\eta\in[0,1]$
\begin{equation}\label{ineq of tails at the cutoff radius}
\sup_{\eta\in[0,1]}\mathbb E\left[\int_{\mathcal O\cap\{|x_1|\geq n_m/2\}}|u^\eta(t,x)|^2\dd x\right]\leq\varepsilon 2^{-4m}.
\end{equation}
Set $v_m^\eta(t)=\psi_{n_m}u^\eta(t)$ and $w_m^\eta(t)=(1-\psi_{n_m})u^\eta(t)$. Therefore, by \eqref{ineq of tails at the cutoff radius} we obtain for every $t\geq T_2$
\begin{equation}\label{ineq of mean square outer cutoff}
\begin{aligned}
\sup_{\eta\in[0,1]}\mathbb E\left[\|v_m^\eta(t)\|_{L^2(\mathcal O)}^2\right]
&=\sup_{\eta\in[0,1]}\mathbb E\left[\int_{\mathcal O}\psi^2_{n_m}(x)|u^\eta(t,x)|^2\dd x\right]\\
&\leq\sup_{\eta\in[0,1]}\mathbb E\left[\int_{\mathcal O\cap\{|x_1|\geq n_m/2\}}|u^\eta(t,x)|^2\dd x\right]\leq\varepsilon 2^{-4m}.
\end{aligned}
\end{equation}
Moreover, since
$\nabla w_m^\eta=(1-\psi_{n_m})\nabla u^\eta-u^\eta\otimes\nabla\psi_{n_m}$ and $ \|\nabla\psi_{n_m}\|_{L^\infty(\mathcal O)}\leq\frac{c_2}{n_m}\leq c_2$, we have
\[
\|w_m^\eta(r)\|_{H_0^1(\mathcal O)}^2\leq c_2\|u^\eta(r)\|_{H_0^1(\mathcal O)}^2\leq c_3\|u^\eta(r)\|_V^2,
\]
where $c_3$ is independent of $m$. Hence, by \eqref{ineq of time averaged H1 energy for noise intensities} we have there exists a constant $c_4>0$ independent of $m$, $R$, $u_0$ and $\eta$ such that for every $R>0$ and $t\geq T(R)$
\begin{equation}\label{ineq of averaged inner cutoff}
\sup_{\eta\in[0,1]}\sup_{u_0\in B_R}\frac{1}{t}\int_0^t\mathbb E\left[\|w_m^\eta(r)\|_{H_0^1(\mathcal O)}^2\right]\dd r\leq c_4.
\end{equation}

For each $m\in\mathbb N_+$, define
\begin{equation}\label{definition of W1 and W2}
\begin{aligned}
W_1^{m,\varepsilon}&=\left\{w\in H_0^1(\mathcal O): w=0\ \text{a.e. on }\mathcal O\setminus\mathcal O_{n_m},\ \|w\|_{H_0^1(\mathcal O)}\leq 2^m\sqrt{c_4/\varepsilon}\right\},\\
W_2^{m,\varepsilon}&=\left\{u\in H:\|u-w\|_{L^2(\mathcal O)}\leq 2^{-m}\ \text{for some }w\in W_1^{m,\varepsilon}\right\}.
\end{aligned}
\end{equation}
Then $W_1^{m,\varepsilon}$ is compact subset in $L^2(\mathcal O)$. Indeed, let $\{w_j\}_{j\geq1}$ be a sequence in $W_1^{m,\varepsilon}$. Hence, there exist a subsequence $\{w_{j_\ell}\}_{\ell\geq1}$ and $w\in H_0^1(\mathcal O)$ such that $w_{j_\ell}\rightharpoonup w$ in $H_0^1(\mathcal O)$. Since $\mathcal O_{n_m}$ is bounded, by the compact embedding theorem we have for a further subsequence (still denoted by $w_{j_\ell}$) satisfying
\[
w_{j_\ell}\to w\quad\text{in }L^2(\mathcal O_{n_m}).
\]
Moreover, since $w_{j_\ell}=0$ a.e. on $\mathcal O\setminus\mathcal O_{n_m}$ for every $\ell$, we have
\[
\int_{\mathcal O\setminus\mathcal O_{n_m}}|w(x)|^2\dd x=\lim_{\ell\to\infty}\int_{\mathcal O\setminus\mathcal O_{n_m}}w_{j_\ell}(x)\cdot w(x)\dd x=0.
\]
Thus $w=0$ a.e. on $\mathcal O\setminus\mathcal O_{n_m}$, and consequently
\[
\|w_{j_\ell}-w\|_{L^2(\mathcal O)}=\|w_{j_\ell}-w\|_{L^2(\mathcal O_{n_m})}\to0.
\]
Finally, since $\|w\|_{H_0^1(\mathcal O)}\leq\liminf_{\ell\to\infty}\|w_{j_\ell}\|_{H_0^1(\mathcal O)}\leq 2^m\sqrt{c_4/\varepsilon},$ we obtain that $w\in W_1^{m,\varepsilon}$. Hence $W_1^{m,\varepsilon}$ is a compact subset in $L^2(\mathcal O)$.

Since $u^\eta(r)=w_m^\eta(r)+v_m^\eta(r)$, on the event $\{w_m^\eta(r)\in W_1^{m,\varepsilon}\}\cap\{\|v_m^\eta(r)\|_{L^2(\mathcal O)}\leq 2^{-m}\}$, we have
\[
\|u^\eta(r)-w_m^\eta(r)\|_{L^2(\mathcal O)}=\|v_m^\eta(r)\|_{L^2(\mathcal O)}\leq 2^{-m}.
\]
Hence $u^\eta(r)\in W_2^{m,\varepsilon}$ by \eqref{definition of W1 and W2}. Consequently, we obtain
\begin{equation}\label{inclusion for the complement of W2}
\mathbb P\left(u^\eta(r)\notin W_2^{m,\varepsilon}\right)\leq\mathbb P\left(w_m^\eta(r)\notin W_1^{m,\varepsilon}\right)+\mathbb P\left(\|v_m^\eta(r)\|_{L^2(\mathcal O)}>2^{-m}\right).
\end{equation}

For each $N\in\mathbb N_+$, set
\begin{equation}\label{definition of finite and infinite intersections}
W_N^\varepsilon=\bigcap_{m=1}^N W_2^{m,\varepsilon},\qquad W^\varepsilon=\bigcap_{m=1}^\infty W_2^{m,\varepsilon}.
\end{equation}
Then $W^\varepsilon$ is a compact subset in $H$.
Since $\mu^\eta$ is an invariant measure of \eqref{SNS with noise intensity}, and by the Fatou lemma we obtain
\begin{equation}\label{ineq of invariant mass outside finite intersections}
\begin{aligned}
\mu^\eta(H\setminus W_N^\varepsilon)
&=\frac{1}{t}\int_0^t\int_H\mathbb P\left(u^\eta(r)\notin W_N^\varepsilon\right)\mu^\eta(\dd u_0)\dd r\\
&=\int_H\left(\frac{1}{t}\int_0^t\mathbb P\left(u^\eta(r)\notin W_N^\varepsilon\right)\dd r\right)\mu^\eta(\dd u_0)\\
&\leq\int_H\left(\sum_{m=1}^N\frac{1}{t}\int_0^t\mathbb P\left(u^\eta(r)\notin W_2^{m,\varepsilon}\right)\dd r\right)\mu^\eta(\dd u_0)\\
&\leq\int_H\sum_{m=1}^N\limsup_{t\to\infty}\frac{1}{t}\int_0^t\mathbb P\left(u^\eta(r)\notin W_2^{m,\varepsilon}\right)\dd r\,\mu^\eta(\dd u_0).
\end{aligned}
\end{equation}

By  \eqref{ineq of averaged inner cutoff}, \eqref{definition of W1 and W2} and the Markov inequality we obtain
\begin{equation}\label{ineq of probability for inner cutoff}
\begin{aligned}
\limsup_{t\to\infty}\frac{1}{t}\int_0^t\mathbb P\left(w_m^\eta(r)\notin W_1^{m,\varepsilon}\right)\dd r
&=\limsup_{t\to\infty}\frac{1}{t}\int_0^t\mathbb P\left(\|w_m^\eta(r)\|_{H_0^1(\mathcal O)}>2^m\sqrt{c_4/\varepsilon}\right)\dd r\\
&\leq\frac{\varepsilon}{2^{2m}c_4}\limsup_{t\to\infty}\frac{1}{t}\int_0^t\mathbb E\left[\|w_m^\eta(r)\|_{H_0^1(\mathcal O)}^2\right]\dd r\\
&\leq\varepsilon 2^{-2m}.
\end{aligned}
\end{equation}
By \eqref{ineq of mean square outer cutoff} and the Markov inequality we obtain for each $t\geq T_2$
\begin{align*}
\frac{1}{t}\int_0^t\mathbb P\left(\|v_m^\eta(r)\|_{L^2(\mathcal O)}>2^{-m}\right)\dd r
&\leq \frac{1}{t}\int_0^{T_2}\dd r+\frac{1}{t}\int_{T_2}^t\mathbb P\left(\|v_m^\eta(r)\|_{L^2(\mathcal O)}>2^{-m}\right)\dd r\\
&\leq\frac{T_2}{t}+\frac{2^{2m}}{t}\int_{T_2}^t\mathbb E\left[\|v_m^\eta(r)\|_{L^2(\mathcal O)}^2\right]\dd r\\
&\leq\frac{T_2}{t}+\frac{t-T_2}{t}\,\varepsilon 2^{-2m}.
\end{align*}
Taking $t\to\infty$ we obtain
\begin{equation}\label{ineq of probability for outer cutoff}
\limsup_{t\to\infty}\frac{1}{t}\int_0^t\mathbb P\left(\|v_m^\eta(r)\|_{L^2(\mathcal O)}>2^{-m}\right)\dd r\leq\varepsilon 2^{-2m}.
\end{equation}
Combining \eqref{inclusion for the complement of W2}, \eqref{ineq of probability for inner cutoff} and \eqref{ineq of probability for outer cutoff} we obtain for every $u_0\in H$
\[
\limsup_{t\to\infty}\frac{1}{t}\int_0^t\mathbb P\left(u^\eta(r)\notin W_2^{m,\varepsilon}\right)\dd r\leq 2\varepsilon 2^{-2m}.
\]
Hence, by \eqref{ineq of invariant mass outside finite intersections} we have for every $N\in\mathbb N_+$
\[
\mu^\eta(H\setminus W_N^\varepsilon)\leq 2\varepsilon\sum_{m=1}^\infty 2^{-2m}=\frac{2\varepsilon}{3}.
\]
Taking $N\to\infty$ we obtain
\[
\mu^\eta(W^\varepsilon)=\lim_{N\to\infty}\mu^\eta(W_N^\varepsilon)\geq 1-\frac{2\varepsilon}{3}\geq 1-\varepsilon.
\]
This completes the proof.
\end{proof}

We next establish the convergence in probability of solutions $u^\eta$ with respect to the noise intensity $\eta$.
\begin{lemma}\label{lemma of continuity in the noise intensity}
Assume that either \textup{(H.1)} or \textup{(H.2)} holds. For each $u_0\in H$, let $\{u^\eta\}_{\eta\in[0,1]}$ be the solutions of \eqref{SNS with noise intensity} with common initial value $u_0$, driven by the same Wiener process $W$. Then, for every $R,T,\delta>0$ and $\eta_0\in[0,1]$, we have
\begin{equation}\label{ineq of continuity in the noise intensity}
\lim_{\substack{\eta\to\eta_0\\ \eta\in[0,1]}}\sup_{\substack{u_0\in H\\ \|u_0\|_H\leq R}}\mathbb P\left(\sup_{0\leq r\leq T}\|u^\eta(r)-u^{\eta_0}(r)\|_H\geq\delta\right)=0.
\end{equation}
\end{lemma}

\begin{proof}
Arguing as in the proof of \eqref{ineq of finite time energy} with $G$ replaced by $\eta G$ and using $\eta\in[0,1]$ we obtain
\begin{equation}\label{ineq of uniform finite time energy for noise intensities}
\sup_{\eta\in[0,1]}\sup_{\substack{u_0\in H\\ \|u_0\|_H\leq R}}\mathbb E\left[\sup_{0\leq t\leq T}\|u^\eta(t)\|_H^2+\int_0^T\|u^\eta(r)\|_V^2\dd r\right]\leq C_{R,T}.
\end{equation}
Fix $\gamma>0$. Then there exists a constant $J=J(\gamma,R,T)>0$ such that
\begin{equation}\label{ineq of probability for the energy threshold}
\sup_{\eta\in[0,1]}\sup_{\substack{u_0\in H\\ \|u_0\|_H\leq R}}\mathbb P\left(\sup_{0\leq t\leq T}\|u^\eta(t)\|_H^2+\int_0^T\|u^\eta(r)\|_V^2\dd r\geq J\right)\leq\frac{C_{R,T}}{J}\leq\frac{\gamma}{2}.
\end{equation}
 Define stopping times
\begin{equation}\label{definition of stopping times for noise intensities}
\begin{aligned}
\tau_J^\eta&:=\inf\left\{t\geq0:\|u^\eta(t)\|_H^2+\int_0^t\|u^\eta(r)\|_V^2\dd r\geq J\right\},\\
\tau_J^{\eta_0}&:=\inf\left\{t\geq0:\|u^{\eta_0}(t)\|_H^2+\int_0^t\|u^{\eta_0}(r)\|_V^2\dd r\geq J\right\},
\end{aligned}
\end{equation}
and let
$$\tau:=\tau_J^\eta\wedge\tau_J^{\eta_0}\wedge T.$$
By \eqref{ineq of probability for the energy threshold} we have
\begin{equation}\label{ineq of exit for noise intensities}
\sup_{\eta\in[0,1]}\sup_{\substack{u_0\in H\\ \|u_0\|_H\leq R}}\mathbb P(\tau<T)\leq\gamma.
\end{equation}

The difference of $u^{\eta}$ and $u^{\eta_0}$ satisfies
\begin{equation}\label{difference equation for two noise intensities}
\left\{
\begin{aligned}
&\dd(u^\eta-u^{\eta_0})+\left(\nu A(u^\eta-u^{\eta_0})+B(u^\eta,u^\eta-u^{\eta_0})+B(u^\eta-u^{\eta_0},u^{\eta_0})\right)\dd r\\
&\qquad=\left(\eta G(u^\eta)-\eta_0G(u^{\eta_0})\right)\dd W_r,\\
&u^\eta(0)-u^{\eta_0}(0)=0.
\end{aligned}
\right.
\end{equation}
 Denote the martingale term by
\[
M_t=2\int_0^t\left(\left(\eta G(u^\eta(r))-\eta_0G(u^{\eta_0}(r))\right)\dd W_r, u^\eta(r)-u^{\eta_0}(r)\right)_H.
\]
Applying the It\^o formula to $\|u^\eta(s)-u^{\eta_0}(s)\|_H^2$ in \eqref{difference equation for two noise intensities} we obtain
\begin{align}\label{p1}
&\dd\|u^\eta(s)-u^{\eta_0}(s)\|_H^2+2\nu\|u^\eta(s)-u^{\eta_0}(s)\|_V^2\dd s=-2b(u^\eta(s)-u^{\eta_0}(s),u^{\eta_0}(s),u^\eta(s)-u^{\eta_0}(s))\dd s\nonumber\\
&\qquad\qquad\quad\qquad\quad+\left\|\eta\left(G(u^\eta(s))-G(u^{\eta_0}(s))\right)+(\eta-\eta_0)G(u^{\eta_0}(s))\right\|_{\mathcal L_2(U;H)}^2\dd s+\dd M_s.
\end{align}
For the first term on the right-hand side of \eqref{p1}, similar to \eqref{ineq of convection term for w} we have
\begin{align*}
&-2b(u^\eta(s)-u^{\eta_0}(s),u^{\eta_0}(s),u^\eta(s)-u^{\eta_0}(s))\\
&\leq\nu\|u^\eta(s)-u^{\eta_0}(s)\|_V^2+C_\nu\|u^{\eta_0}(s)\|_V^2\|u^\eta(s)-u^{\eta_0}(s)\|_H^2.
\end{align*}
For the second term on the right-hand side of \eqref{p1}, by (H.2) we have
\begin{align}
&\left\|\eta\left(G(u^\eta(s))-G(u^{\eta_0}(s))\right)+(\eta-\eta_0)G(u^{\eta_0}(s))\right\|_{\mathcal L_2(U;H)}^2\nonumber\\
&\leq 2L_G^2\|u^\eta(s)-u^{\eta_0}(s)\|_H^2+2|\eta-\eta_0|^2\left(a+b\|u^{\eta_0}(s)\|_H^2\right).
\end{align}
Then we obtain
\begin{equation}\label{diff ineq for the two noise intensities}
\begin{aligned}
&\dd\|u^\eta(s)-u^{\eta_0}(s)\|_H^2+\nu\|u^\eta(s)-u^{\eta_0}(s)\|_V^2\dd s\\
&\leq\left(C_\nu\|u^{\eta_0}(s)\|_V^2+2L_G^2\right)\|u^\eta(s)-u^{\eta_0}(s)\|_H^2\dd s
+2|\eta-\eta_0|^2\left(a+b\|u^{\eta_0}(s)\|_H^2\right)\dd s+\dd M_s.
\end{aligned}
\end{equation}
Integrating \eqref{diff ineq for the two noise intensities} over $[0,r\wedge\tau]$ and taking the supremum over $0\leq r\leq t$ we obtain for every $t\in[0,T]$
\begin{align*}
\sup_{0\leq r\leq t}\|u^\eta(r\wedge\tau)-u^{\eta_0}(r\wedge\tau)\|_H^2
&\leq 2|\eta-\eta_0|^2\int_0^{t\wedge\tau}\left(a+b\|u^{\eta_0}(s)\|_H^2\right)\dd s+\sup_{0\leq r\leq t}|M_{r\wedge\tau}|\\
&\quad+\int_0^{t\wedge\tau}\left(C_\nu\|u^{\eta_0}(s)\|_V^2+2L_G^2\right)\|u^\eta(s)-u^{\eta_0}(s)\|_H^2\dd s.
\end{align*}
By \eqref{definition of stopping times for noise intensities}, applying the Gronwall inequality we obtain
\begin{equation}\label{ineq of pathwise difference for noise intensities}
\sup_{0\leq r\leq t}\|u^\eta(r\wedge\tau)-u^{\eta_0}(r\wedge\tau)\|_H^2
\leq C_{J,T}\left(|\eta-\eta_0|^2+\sup_{0\leq r\leq t}|M_{r\wedge\tau}|\right),
\end{equation}
where $C_{J,T}$ is independent of $\omega$, $\eta$, $\eta_0$ and $u_0$.
Taking expectations in \eqref{ineq of pathwise difference for noise intensities} we obtain for every $t\in[0,T]$
\begin{equation}\label{ineq of expection of difference for noise intensities}
\mathbb E\left[\sup_{0\leq r\leq t}\|u^\eta(r\wedge\tau)-u^{\eta_0}(r\wedge\tau)\|_H^2\right]\leq C_{J,T}|\eta-\eta_0|^2+C_{J,T}\mathbb E\left[\sup_{0\leq r\leq t}|M_{r\wedge\tau}|\right].
\end{equation}
To estimate the last term, we write
\begin{align*}
M_t&=2\int_0^t\left(\left(\eta G(u^\eta(s))-\eta_0G(u^{\eta_0}(s))\right)\dd W_s, u^\eta(s)-u^{\eta_0}(s)\right)_H\\
&=2(\eta-\eta_0)\int_0^t\left(G(u^\eta(s))\dd W_s, u^\eta(s)-u^{\eta_0}(s)\right)_H\\
&\quad+2\eta_0\int_0^t\left(\left(G(u^\eta(s))-G(u^{\eta_0}(s))\right)\dd W_s, u^\eta(s)-u^{\eta_0}(s)\right)_H.
\end{align*}
By \eqref{definition of stopping times for noise intensities}, the BDG inequality and the Young inequality we obtain
\begin{equation}\label{ineq of first martingale for noise intensities}
\begin{aligned}
&2C_{J,T}|\eta-\eta_0|\mathbb E\left[\sup_{0\leq r\leq t}\left|\int_0^{r\wedge\tau}\left(G(u^\eta(s))\dd W_s, u^\eta(s)-u^{\eta_0}(s)\right)_H\right|\right]\\
&\leq C_{J,T}|\eta-\eta_0|\mathbb E\left[\left(\int_0^{t\wedge\tau}\|G(u^\eta(s))\|_{\mathcal L_2(U;H)}^2\|u^\eta(s)-u^{\eta_0}(s)\|_H^2\dd s\right)^{1/2}\right]\\
&\leq C_{J,T}|\eta-\eta_0|\mathbb E\left[\left(\int_0^{t\wedge\tau}(a+bJ)\|u^\eta(s)-u^{\eta_0}(s)\|_H^2\dd s\right)^{1/2}\right]\\
&\leq C_{J,T}|\eta-\eta_0|^2+\mathbb E\left[\int_0^{t\wedge\tau}\|u^\eta(s)-u^{\eta_0}(s)\|_H^2\dd s\right].
\end{aligned}
\end{equation}
By \textup{(H.2)}, the BDG inequality and the Young inequality we obtain
\begin{equation}\label{ineq of second martingale for noise intensities}
\begin{aligned}
&2C_{J,T}\eta_0\mathbb E\left[\sup_{0\leq r\leq t}\left|\int_0^{r\wedge\tau}\left(\left(G(u^\eta(s))-G(u^{\eta_0}(s))\right)\dd W_s, u^\eta(s)-u^{\eta_0}(s)\right)_H\right|\right]\\
&\leq C_{J,T}\mathbb E\left[\left(\int_0^{t\wedge\tau}\|G(u^\eta(s))-G(u^{\eta_0}(s))\|_{\mathcal L_2(U;H)}^2\|u^\eta(s)-u^{\eta_0}(s)\|_H^2\dd s\right)^{1/2}\right]\\
&\leq C_{J,T}\mathbb E\left[\left(\int_0^{t\wedge\tau}\|u^\eta(s)-u^{\eta_0}(s)\|_H^4\dd s\right)^{1/2}\right]\\
&\leq C_{J,T}\mathbb E\left[\sup_{0\leq r\leq t}\|u^\eta(r\wedge\tau)-u^{\eta_0}(r\wedge\tau)\|_H\left(\int_0^{t\wedge\tau}\|u^\eta(s)-u^{\eta_0}(s)\|_H^2\dd s\right)^{1/2}\right]\\
&\leq\frac12\mathbb E\left[\sup_{0\leq r\leq t}\|u^\eta(r\wedge\tau)-u^{\eta_0}(r\wedge\tau)\|_H^2\right]+C_{J,T}\mathbb E\left[\int_0^{t\wedge\tau}\|u^\eta(s)-u^{\eta_0}(s)\|_H^2\dd s\right].
\end{aligned}
\end{equation}
By \eqref{ineq of expection of difference for noise intensities}--\eqref{ineq of second martingale for noise intensities} we obtain for every $t\in[0,T]$
\begin{align*}
&\mathbb E\left[\sup_{0\leq r\leq t}\|u^\eta(r\wedge\tau)-u^{\eta_0}(r\wedge\tau)\|_H^2\right]\\
&\leq C_{J,T}|\eta-\eta_0|^2+C_{J,T}\mathbb E\left[\int_0^{t\wedge\tau}\|u^\eta(s)-u^{\eta_0}(s)\|_H^2\dd s\right]\\
&\leq C_{J,T}|\eta-\eta_0|^2+C_{J,T}\int_0^t\mathbb E\left[\sup_{0\leq r\leq s}\|u^\eta(r\wedge\tau)-u^{\eta_0}(r\wedge\tau)\|_H^2\right]\dd s.
\end{align*}
Applying the Gronwall inequality and taking $t=T$ we obtain
\begin{equation}\label{ineq of stopped difference for noise intensities}
\mathbb E\left[\sup_{0\leq t\leq T}\|u^\eta(t\wedge\tau)-u^{\eta_0}(t\wedge\tau)\|_H^2\right]\leq C_{J,T}|\eta-\eta_0|^2.
\end{equation}
On the event $\{\tau=T\}$ we have $t\wedge\tau=t$ for every $t\in[0,T]$. Therefore, by the Markov inequality, \eqref{ineq of exit for noise intensities} and \eqref{ineq of stopped difference for noise intensities} we obtain 
\begin{align*}
&\mathbb P\left(\sup_{0\leq t\leq T}\|u^\eta(t)-u^{\eta_0}(t)\|_H\geq\delta\right)\\
&\leq\mathbb P(\tau<T)+\mathbb P\left(\tau=T,\ \sup_{0\leq t\leq T}\|u^\eta(t)-u^{\eta_0}(t)\|_H\geq\delta\right)\\
&=\mathbb P(\tau<T)+\mathbb P\left(\tau=T,\ \sup_{0\leq t\leq T}\|u^\eta(t\wedge\tau)-u^{\eta_0}(t\wedge\tau)\|_H\geq\delta\right)\\
&\leq\mathbb P(\tau<T)+\mathbb P\left(\sup_{0\leq t\leq T}\|u^\eta(t\wedge\tau)-u^{\eta_0}(t\wedge\tau)\|_H\geq\delta\right)\\
&\leq\mathbb P(\tau<T)+\frac{1}{\delta^2}\mathbb E\left[\sup_{0\leq t\leq T}\|u^\eta(t\wedge\tau)-u^{\eta_0}(t\wedge\tau)\|_H^2\right]\\
&\leq\gamma+\frac{C_{J,T}}{\delta^2}|\eta-\eta_0|^2.
\end{align*}
Taking the limit as $\eta\to\eta_0$ with $\eta\in[0,1]$ and $\gamma\to 0$ we obtain \eqref{ineq of continuity in the noise intensity}.
This completes the proof.
\end{proof}

\begin{proof}[\normalfont\bfseries Proof of Theorem~\ref{theorem of stability of invariant measures}]
Let $\eta_n\to\eta_0$ in $[0,1]$ and let $\mu^{\eta_n}\in\mathcal I^{\eta_n}$ for every $n\geq1$. By Lemma~\ref{lemma of tightness of invariant measures}, the family $\bigcup_{\eta\in[0,1]}\mathcal I^\eta$ is tight in $H$. Hence, there exist a subsequence $\{\mu^{\eta_{n_k}}\}_{k\geq1}$ and $\mu^{\eta_0}\in\mathcal P(H)$ such that $\mu^{\eta_{n_k}}\to\mu^{\eta_0}$ weakly in $H$ as $k\to\infty$.
By Lemma~\ref{lemma of continuity in the noise intensity}, \cite[Theorem~6.1]{LiWangWang2022} (and \cite[Theorem~2.1]{ChenDongJiangZhai2020} for $\eta_0=0$) we have that $\mu^{\eta_0}$ is an invariant probability measure of \eqref{SNS with noise intensity} with $\eta=\eta_0$. Thus $\mu^{\eta_0}\in\mathcal I^{\eta_0}$, which completes the proof.
\end{proof}

\begingroup

We next show that the subsequence of invariant measures obtained in Theorem~\ref{theorem of stability of invariant measures} converges in the quadratic Wasserstein distance.

\begin{proof}[\normalfont\bfseries Proof of Theorem~\ref{theorem of Wasserstein convergence of invariant measures}~\textup{(i)}]
We give the proof only for the multiplicative noise case. By the same argument as in the proof of Lemma~\ref{lemma of pth moment estimates}, estimate \eqref{ineq of pth moment} holds for \eqref{SNS with noise intensity} uniformly in $\eta$. In particular, for every $u_0\in H$ and $\eta\in[0,1]$ we have
\begin{align*}
\mathbb E\left[\|u^\eta(t;u_0)\|_H^p\right]\leq e^{-c_5t}\|u_0\|_H^p+c_6,\qquad t\geq0.
\end{align*}
Here $c_5=\frac p4(2\nu\lambda-(p-1)b)>0$ depends only on $p$, $\nu$, $\lambda$ and $b$, and $c_6>0$ depends only on $p$, $\nu$, $\lambda$, $a$, $b$ and $f$. Both constants are independent of $\eta$, $u_0$ and $t$.

Let $\eta\in[0,1]$ and $\mu^\eta\in\mathcal I^\eta$. For $M>0$, set $\varphi_M(u_0)=\min\{\|u_0\|_H^p,M\}$. Since $\varphi_M\in C_b(H)$, by the invariance of $\mu^\eta$ and the above estimate we obtain for every $t\geq0$
\begin{align*}
\int_H\varphi_M(u_0)\mu^\eta(\dd u_0)
&=\int_H P_t^\eta\varphi_M(u_0)\mu^\eta(\dd u_0)\\
&\leq\int_H\min\left\{M,\mathbb E\left[\|u^\eta(t;u_0)\|_H^p\right]\right\}\mu^\eta(\dd u_0)\\
&\leq\int_H\min\left\{M,e^{-c_5t}\|u_0\|_H^p+c_6\right\}\mu^\eta(\dd u_0).
\end{align*}
Hence, by the dominated convergence theorem we obtain
\begin{align*}
\int_H\varphi_M(u_0)\mu^\eta(\dd u_0)\leq\min\{M,c_6\}\leq c_6.
\end{align*}
Letting $M\to\infty$ and using the monotone convergence theorem we obtain $\int_H\|u_0\|_H^p\mu^\eta(\dd u_0)\leq c_6$. Since $c_6$ is independent of $\eta$ and $\mu^\eta$, we have
\begin{align}\label{ineq of uniform pth moments of invariant measures}
\sup_{\eta\in[0,1]}\sup_{\mu^\eta\in\mathcal I^\eta}
\int_H\|u_0\|_H^p\mu^\eta(\dd u_0)\leq c_6.
\end{align}
This proves \eqref{uniform pth moment bound for invariant measures}. Since $p>2$, by the H\"older inequality and \eqref{ineq of uniform pth moments of invariant measures} we obtain $m_2(\mu^\eta)\leq c_6^{2/p}$ for every $\eta\in[0,1]$ and $\mu^\eta\in\mathcal I^\eta$. Thus $\mathcal I^\eta\subset\mathcal P_2(H)$ for every $\eta\in[0,1]$.

\medskip
\noindent\textbf{Proof of Theorem~\ref{theorem of Wasserstein convergence of invariant measures}~\textup{(ii)}.}
Let $\eta_n\to\eta_0$ in $[0,1]$ and let $\mu^{\eta_n}\in\mathcal I^{\eta_n}$ for every $n\geq1$. By Theorem~\ref{theorem of stability of invariant measures}, the sequence $\{\mu^{\eta_n}\}_{n\geq1}$ has a weakly convergent subsequence on $H$. Let $\{\mu^{\eta_{n_k}}\}_{k\geq1}$ be any such subsequence and denote its weak limit by $\mu^{\eta_0}$. As shown in the proof of Theorem~\ref{theorem of stability of invariant measures}, $\mu^{\eta_0}\in\mathcal I^{\eta_0}$. We next show that $m_2(\mu^{\eta_{n_k}})\to m_2(\mu^{\eta_0})$ as $k\to\infty$.

Let $p>2$ be as in \textup{(i)}. Since $\|u_0\|_H^2\leq R^{2-p}\|u_0\|_H^p$ for $\|u_0\|_H>R>0$, by \eqref{ineq of uniform pth moments of invariant measures} we obtain
\begin{align}\label{ineq of uniform second moment tails of invariant measures}
\sup_{\eta\in[0,1]}\sup_{\mu^\eta\in\mathcal I^\eta}
\int_{\{\|u_0\|_H>R\}}\|u_0\|_H^2\mu^\eta(\dd u_0)
\leq c_6R^{2-p}.
\end{align}
For $R>0$, set $\Theta_R(u_0)=\min\{\|u_0\|_H^2,R^2\}$. By \eqref{ineq of uniform second moment tails of invariant measures} we have for every $\eta\in[0,1]$ and $\mu^\eta\in\mathcal I^\eta$
\begin{align*}
0\leq m_2(\mu^\eta)-\int_H\Theta_R(u_0)\mu^\eta(\dd u_0)
=\int_{\{\|u_0\|_H>R\}}\bigl(\|u_0\|_H^2-R^2\bigr)\mu^\eta(\dd u_0)
\leq c_6R^{2-p}.
\end{align*}
Applying this estimate to $\mu^{\eta_{n_k}}$ and $\mu^{\eta_0}$ we obtain
\begin{align*}
&\left|m_2(\mu^{\eta_{n_k}})-m_2(\mu^{\eta_0})\right|\\
&\leq\left|\int_H\Theta_R(u_0)\mu^{\eta_{n_k}}(\dd u_0)-\int_H\Theta_R(u_0)\mu^{\eta_0}(\dd u_0)\right|+2c_6R^{2-p}.
\end{align*}
For fixed $R>0$, since $\Theta_R\in C_b(H)$ and $\mu^{\eta_{n_k}}$ converges weakly to $\mu^{\eta_0}$ on $H$, we obtain
\begin{align*}
\limsup_{k\to\infty}\left|m_2(\mu^{\eta_{n_k}})-m_2(\mu^{\eta_0})\right|\leq2c_6R^{2-p}.
\end{align*}
Letting $R\to\infty$ and using $p>2$ we obtain $m_2(\mu^{\eta_{n_k}})\to m_2(\mu^{\eta_0})$. Hence, by Villani~\cite[Definition~6.8 and Theorem~6.9]{Villani2009} we obtain \eqref{convergence of invariant measures in the quadratic Wasserstein distance}. This completes the proof.
\end{proof}
\endgroup

\section{Appendix.  Well-posedness of strong solutions}\label{appendix of well-posedness}

In the appendix, we establish the existence and uniqueness of strong solutions of  \eqref{euqation of SNS}.
\begin{lemma}\label{lemma of well-posedness in V}
Assume that either \textup{(H.1)} holds with $Q\in\mathcal L_2(U;V)$ or both \textup{(H.2)} and \textup{(H.3)} hold with $G:V\to\mathcal L_2(U;V)$.  Let $u(s)$, $s>0$, be an $\mathcal F_s$-measurable $V$-valued initial value with $\mathbb E[\|u(s)\|_V^2]<\infty$. Then for every $T>s$, equations \eqref{euqation of SNS} with initial value $u(s)$  admit a pathwise unique global solution $u$ satisfying
\begin{align*}
u\in C([s,T];V)\cap L^2(s,T;D(A)),\qquad \mathcal D(u)\in L^2(s,T;H),\quad \mathbb P\text{-a.s.}
\end{align*}
The following identity holds $\mathbb P$-a.s. for every $t\in[s,T]$
\begin{align*}
u(t)=u(s)+\int_s^t \mathcal D(u(r))\dd r+\int_s^t G(u(r))\dd W_r.
\end{align*}
\end{lemma}

\begin{proof} In what follows, we only concern the proof of multiplicative noise case. As mentioned in the introduction, there exists a unique solution $u$ of \eqref{euqation of SNS} with regularity $u\in L^2(\Omega; C([s,T];H)\cap L^2(s,T;V))$.
Then, by \eqref{linear growth of G in V} we obtain
\begin{align}\label{integrability of G in V}
\mathbb E\left[\int_s^T\|G(u(r))\|_{\mathcal L_2(U;V)}^2\dd r\right]
\leq C\left(T-s+\mathbb E\left[\int_s^T\|u(r)\|_V^2\dd r\right]\right)<\infty.
\end{align}
Define the process
\begin{align*}
z(t)=\int_s^t e^{-\nu(t-r)A}G(u(r))\dd W_r,\qquad t\in[s,T].
\end{align*}
By \eqref{integrability of G in V} we obtain
\begin{align}\label{regularity of z}
z\in C([s,T];V)\cap L^2(s,T;D(A)),\quad \mathbb P\text{-a.s.}
\end{align}
Note that the process $z$ is the solution of the following stochastic Stokes equations in $H$:
\begin{align*}
\begin{cases}
\dd z(t)+\nu Az(t)\dd t=G(u(t))\dd W_t, & t\in[s,T],\\
z(s)=0.
\end{cases}
\end{align*}
Let $y(t)=u(t)-z(t)$. Then, by \eqref{euqation of SNS} we see that $y$ satisfies the following random differential equations in $V^*$:
\begin{align}\label{equation of y}
\begin{cases}
\dd y(t)+\nu Ay(t)\dd t=Pf\dd t-B(y(t)+z(t),y(t)+z(t))\dd t, & t\in[s,T],\\
y(s)=u(s).
\end{cases}
\end{align}
We next show that the equations \eqref{equation of y} admit a unique solution $y\in C([s,T];V)\cap L^2(s,T;D(A))$, $\mathbb P\text{-a.s.}$,
which is divided into three steps.

\noindent\textbf{Step 1.} We first show that for some $\ell\in(0,T-s]$, the equations \eqref{equation of y} admit a local 
solution $y_*$. To this end, we use a fixed point argument. 

Set $I=[s,s+\ell]\subset[s,T]$ with $\ell>0$. We equip $X_I=C(I;V)\cap L^2(I;D(A))$ with the norm
\begin{align*}
\|v\|_{X_I}=\sup_{r\in I}\|v(r)\|_V+\left(\int_I\|Av(r)\|_H^2\dd r\right)^{1/2}.
\end{align*}
For every $v\in X_I$, we consider the following linear Stokes equations
\begin{align}\label{linear stokes equation}
\begin{cases}
\dd\xi(t)+\nu A\xi(t)\dd t=Pf\dd t-B(v(t)+z(t),v(t)+z(t))\dd t, & t\in I,\\
\xi(s)=u(s).
\end{cases}
\end{align}
By the H\"older inequality we obtain for every $v,w\in X_I$
\begin{align*}
\int_I\|B(v(r),w(r))\|_H^2\dd r
&\leq\int_I\|v(r)\|_{L^4(\mathcal O)}^2\|\nabla w(r)\|_{L^4(\mathcal O)}^2\dd r\\
&\leq C\left(\sup_{r\in I}\|v(r)\|_V^2\right)\left(\sup_{r\in I}\|w(r)\|_V\right)\int_I\|Aw(r)\|_H\dd r\\
&\leq C\ell^{1/2}\|v\|_{X_I}^2\|w\|_{X_I}^2,
\end{align*}
which along with \eqref{regularity of z} yields that $Pf-B(v+z,v+z)\in L^2(I;H)$. 
Then, we obtain that the equations \eqref{linear stokes equation} admit a unique solution $\xi\in X_I$ with $\partial_t\xi\in L^2(I;H)$. Therefore, we define a mapping $\Phi:X_I\to X_I$ by $\Phi(v)=\xi$, and a fixed point of $\Phi$ is a solution of \eqref{equation of y} on $I$. To apply the Banach fixed point theorem, we need to show that for some $R>0$, $\Phi$ maps $\mathcal B_R=\{v\in X_I:\|v\|_{X_I}\leq R\}$ into itself and is a contraction on $\mathcal B_R$.

Taking the inner product of the equation \eqref{linear stokes equation} with $A\xi$ in $H$ and using 
the H\"older inequality we obtain
\begin{align*}
\frac12\frac{\dd}{\dd r}\|\xi(r)\|_V^2+\nu\|A\xi(r)\|_H^2
&=\bigl(Pf-B(v(r)+z(r),v(r)+z(r)),A\xi(r)\bigr)_H\\
&\leq\frac{\nu}{2}\|A\xi(r)\|_H^2+C_\nu\|Pf-B(v(r)+z(r),v(r)+z(r))\|_H^2.
\end{align*}
Integrating the above inequality over $[s,t]$ and using $\xi=\Phi(v)$ we obtain for every $t\in I$
\begin{align*}
&\|\Phi(v)(t)\|_V^2+\nu\int_s^t\|A\Phi(v)(r)\|_H^2\dd r\leq\|u(s)\|_V^2+C_\nu\int_s^t\|Pf-B(v(r)+z(r),v(r)+z(r))\|_H^2\dd r.
\end{align*}
Set $Z=\|z\|_{X_{[s,T]}}$. Since $\|z\|_{X_I}\leq Z$, we obtain for every $v\in\mathcal B_R$
\begin{align}
\|\Phi(v)\|_{X_I}
&\leq C_\nu\|u(s)\|_V+C_\nu\ell^{1/2}\|Pf\|_H+C_\nu\|B(v+z,v+z)\|_{L^2(I;H)}\nonumber\\
&\leq C_\nu\|u(s)\|_V+C_\nu\ell^{1/2}\|Pf\|_H+C_\nu\ell^{1/4}(R+Z)^2.\label{ineq of Phi in XI}
\end{align}
Moreover, for every $v_1,v_2\in\mathcal B_R$, by $\xi_1=\Phi(v_1)$ and $\xi_2=\Phi(v_2)$ we obtain
\begin{align}
\|\Phi(v_1)-\Phi(v_2)\|_{X_I}
&\leq C_\nu\|B(v_1-v_2,v_1+z)+B(v_2+z,v_1-v_2)\|_{L^2(I;H)}\nonumber\\
&\leq 2C_\nu\ell^{1/4}(R+Z)\|v_1-v_2\|_{X_I},\label{ineq of contraction of Phi in XI}
\end{align}
where $C_\nu>0$ depends only on $\nu$ but not on $I$ or $R$. Choose $R=2C_\nu\|u(s)\|_V+2$ and then take $\ell\in(0,T-s]$ sufficiently small such that
\begin{align*}
C_\nu\ell^{1/2}\|Pf\|_H+C_\nu\ell^{1/4}(R+Z)^2\leq\frac R2,\qquad 2C_\nu\ell^{1/4}(R+Z)\leq\frac12.
\end{align*}
It follows from \eqref{ineq of Phi in XI} and \eqref{ineq of contraction of Phi in XI} that $\Phi$ maps $\mathcal B_R$ into itself and is a contraction on $\mathcal B_R$. Therefore, by the Banach fixed point theorem there exists a unique $y_*\in\mathcal B_R$ such that $\Phi(y_*)=y_*$. Thus, we  obtain that $y^*$ is a solution of \eqref{equation of y} with regularity $\frac{\dd y_*}{\dd t}\in L^2(I;H)$.

\medskip
\noindent\textbf{Step 2.} We proceed to show that the solution $y_*$ of \eqref{equation of y} coincides with $y=u-z$ on $I$. 

Set $u_*=y_*+z$ and $w=u_*-u=y_*-y$. Then we obtain the following equations for $w$ in $V^*$:
\begin{align}\label{equation of w}
\begin{cases}
\dd w(t)+\nu Aw(t)\dd t+B(u_*(t),w(t))\dd t+B(w(t),u(t))\dd t=0, & t\in I,\\
w(s)=0.
\end{cases}
\end{align}
Since $u_*,u\in C(I;H)\cap L^2(I;V)$ and $\|B(v,v)\|_{V^*}\leq C\|v\|_H\|v\|_V$ for every $v\in V$, we have $\frac{\dd w}{\dd t}\in L^2(I;V^*)$. Testing \eqref{equation of w} with $w$  we obtain
\begin{align*}
\frac12\frac{\dd}{\dd r}\|w(r)\|_H^2+\nu\|w(r)\|_V^2
&=-b(w(r),u(r),w(r))\\
&\leq\|w(r)\|_{L^4(\mathcal O)}^2\|\nabla u(r)\|_{L^2(\mathcal O)}\\
&\leq C\|w(r)\|_H\|w(r)\|_V\|u(r)\|_V\\
&\leq\frac{\nu}{2}\|w(r)\|_V^2+C_\nu\|u(r)\|_V^2\|w(r)\|_H^2.
\end{align*}
By the Gronwall inequality we obtain for every $t\in I$
\begin{align*}
\|w(t)\|_H^2\leq\|w(s)\|_H^2\exp\left(2C_\nu\int_s^t\|u(r)\|_V^2\dd r\right)=0.
\end{align*}
Thus $u_*=u$ and $y_*=y$ on $I$.

\medskip
\noindent\textbf{Step 3.} We  finally show that the local solution of \eqref{equation of y} can be extended to the interval $[s,T]$ for every $T>s$.

Let $t_0\in(s,T]$ be such that $y\in X_{[s,t_0]}$ and $\frac{\dd y}{\dd t}\in L^2(s,t_0;H)$. We claim that there exists a finite constant $K_T(\omega)$, independent of $t_0$, such that
\begin{align}\label{ineq of uniform V norm of y}
\sup_{s\leq r\leq t_0}\|y(r)\|_V^2\leq K_T(\omega).
\end{align}
Taking the inner product of \eqref{equation of y} with $2Ay(r)$ in $H$ we obtain
\begin{align*}
\frac{\dd}{\dd r}\|y(r)\|_V^2+2\nu\|Ay(r)\|_H^2
&=-2(B(u(r),u(r)),Ay(r))_H+2(Pf,Ay(r))_H.
\end{align*}
By the H\"older inequality and the interpolation inequality we have
\begin{align*}
&2|(B(u(r),u(r)),Ay(r))_H|\\
&\leq C\|u(r)\|_H^{1/2}\|u(r)\|_V\|Au(r)\|_H^{1/2}\|Ay(r)\|_H\\
&\leq C\|u(r)\|_H^{1/2}\|u(r)\|_V\bigl(\|Ay(r)\|_H+\|Az(r)\|_H\bigr)^{3/2}\\
&\leq\frac{\nu}{4}\bigl(\|Ay(r)\|_H+\|Az(r)\|_H\bigr)^2+C_\nu\|u(r)\|_H^2\|u(r)\|_V^4\\
&\leq\frac{\nu}{2}\|Ay(r)\|_H^2+\frac{\nu}{2}\|Az(r)\|_H^2+C_\nu\|u(r)\|_H^2\|u(r)\|_V^4.
\end{align*}
By the Young inequality we have
\begin{align*}
2|(Pf,Ay(r))_H|\leq\frac{\nu}{2}\|Ay(r)\|_H^2+C_\nu\|Pf\|_H^2.
\end{align*}
Combining the above estimates and using $\|u\|_V^2\leq2\|y\|_V^2+2\|z\|_V^2$ we obtain
\begin{align}
\frac{\dd}{\dd r}\|y(r)\|_V^2+\nu\|Ay(r)\|_H^2\nonumber&\leq C_\nu\|u(r)\|_H^2\|u(r)\|_V^4+C_\nu\bigl(\|Az(r)\|_H^2+\|Pf\|_H^2\bigr)\nonumber\\
&\leq C_\nu\|u(r)\|_H^2\|u(r)\|_V^2\bigl(\|y(r)\|_V^2+\|z(r)\|_V^2\bigr)\nonumber+C_\nu\bigl(\|Az(r)\|_H^2+\|Pf\|_H^2\bigr)\nonumber\\
&=a(r)\|y(r)\|_V^2+g(r),\label{diff ineq of V-energy of y}
\end{align}
where we set
\begin{align*}
a(r)&=C_\nu\|u(r)\|_H^2\|u(r)\|_V^2,\\
g(r)&=a(r)\|z(r)\|_V^2+C_\nu\bigl(\|Az(r)\|_H^2+\|Pf\|_H^2\bigr).
\end{align*}
By \eqref{regularity of z} and the fact that $u\in C([s,T];H)\cap L^2(s,T;V)$ we have $\mathbb P$-a.s.
\begin{align*}
\int_s^T a(r)\dd r
&\leq C_\nu\sup_{s\leq r\leq T}\|u(r)\|_H^2\int_s^T\|u(r)\|_V^2\dd r<\infty,
\end{align*}
and
\begin{align*}
\int_s^T g(r)\dd r
&\leq\sup_{s\leq r\leq T}\|z(r)\|_V^2\int_s^T a(r)\dd r\\
&\quad+C_\nu\int_s^T\|Az(r)\|_H^2\dd r+C_\nu(T-s)\|Pf\|_H^2<\infty.
\end{align*}
Hence $a,g\in L^1(s,T)$, $\mathbb P$-a.s. 

Applying the Gronwall inequality to \eqref{diff ineq of V-energy of y} we obtain for every $t\in[s,t_0]$
\begin{align*}
\|y(t)\|_V^2
&\leq\left(\|u(s)\|_V^2+\int_s^t g(r)\dd r\right)\exp\left(\int_s^t a(r)\dd r\right)\\
&\leq\left(\|u(s)\|_V^2+\int_s^T g(r)\dd r\right)\exp\left(\int_s^T a(r)\dd r\right)=K_T(\omega)<\infty.
\end{align*}
This proves \eqref{ineq of uniform V norm of y}. Moreover, integrating \eqref{diff ineq of V-energy of y} over $[s,t]$ and using \eqref{ineq of uniform V norm of y} we obtain for every $t\in[s,t_0]$
\begin{align*}
\nu\int_s^t\|Ay(r)\|_H^2\dd r
&\leq\|u(s)\|_V^2+\int_s^t a(r)\|y(r)\|_V^2\dd r+\int_s^t g(r)\dd r\\
&\leq\|u(s)\|_V^2+K_T(\omega)\int_s^T a(r)\dd r+\int_s^T g(r)\dd r<\infty.
\end{align*}

Since $K_T(\omega)$ is independent of $t_0$, by \eqref{ineq of uniform V norm of y} we can extend the local solution of \eqref{equation of y} to $[s,T]$ for every $T>s$. Therefore, we have $\mathbb P\text{-a.s.}$
\begin{align*}
y\in C([s,T];V)\cap L^2(s,T;D(A)),\qquad \frac{\dd y}{\dd t}\in L^2(s,T;H).
\end{align*}
By \eqref{regularity of z} and \eqref{equation of y} we obtain $\mathbb P\text{-a.s.}$
\begin{align*}
&u=y+z\in C([s,T];V)\cap L^2(s,T;D(A)),\\
&\mathcal D(u)=\frac{\dd y}{\dd t}-\nu Az\in L^2(s,T;H),
\end{align*}
and
\begin{align*}
u(t)=u(s)+\int_s^t\mathcal D(u(r))\dd r+\int_s^t G(u(r))\dd W_r,
\end{align*}
in $H$ for all $t\in[s,T]$. This completes the proof.
\end{proof}

\noindent\textbf{Acknowledgements.} D.~Huang is supported by Science Challenge Project, No.~TZ2026004, and the National Natural Science Foundation of China
(Grant No.~12471228).
Z.~Qiu is supported by the National Natural Science Foundation of China
(Grant No.~12401305), the Natural Science Foundation of Jiangsu Province (Grant No.~BK20240721) and the project under Grant No.~\mbox{202602-YJRC-XX-005}.

\noindent\textbf{Statements and Declarations.} On behalf of all authors, the corresponding author states that
there is no conflict of interest. There is no associated data used in this paper.

\end{document}